\documentclass{article}
\usepackage{amssymb,amsmath,amsthm,color,amsfonts}
\usepackage[english]{babel}
\usepackage{tikz}
\usepackage{geometry}
\usepackage[colorlinks=true,linkcolor=blue!60!black,citecolor=green!40!black,urlcolor=blue!60!black,bookmarks=false,pdftitle={Measure-valued fractal transforms for generalized iterated function systems},pdfauthor={Elismar R. Oliveira}]{hyperref}
\def\Lip{\mathop{\rm Lip}\nolimits}
\def\diam{\mathop{\rm diam}\nolimits}
\def\esssup{\mathop{\rm ess\,sup}}
\newtheorem{theorem}{Theorem}[section]
\newtheorem{lemma}[theorem]{Lemma}
\newtheorem{proposition}[theorem]{Proposition}
\newtheorem{corollary}[theorem]{Corollary}
\theoremstyle{definition}
\newtheorem{definition}[theorem]{Definition}
\newtheorem{remark}[theorem]{Remark}
\newtheorem{example}[theorem]{Example}
\newcommand{\R}{\mathbb{R}}
\newcommand{\Pp}{\mathcal{P}}               
\newcommand{\PG}{\mathcal{P}_1(G)}          
\newcommand{\Y}{\mathcal{Y}}                
\newcommand{\T}{\mathcal{T}}                
\newcommand{\Rr}{\mathcal{R}}               
\newcommand{\J}{\mathcal{J}}                
\newcommand{\B}{\mathcal{B}}                
\newcommand{\Dd}{\mathcal{D}}               
\newcommand{\dMK}{d_{MK}}                   
\newcommand{\dY}{d_{\mathcal{Y}}}
\newcommand{\pf}{_{\#}}                     
\newcommand{\pr}{\mathrm{pr}}
\newcommand{\one}{\mathbf{1}}
\newcommand{\lift}[1]{\widehat{#1}}         
\renewenvironment{proof}[1][.]{%
\medskip\noindent{\bf Proof#1 }}{%
\hfill$\blacksquare$\medskip}
\usetikzlibrary{arrows.meta,calc,decorations.pathreplacing}
\tikzset{
  declare function={dens(\t,\m,\s,\h)=\h*exp(-((\t-\m)/\s)^2);},
  every picture/.style={line cap=round,line join=round,>={Stealth[length=2.2mm]}},
  plane/.style={thick,fill=gray!6,draw=black!80},
  greyaxis/.style={very thick},
  curvestyle/.style={thick,smooth,draw=blue!60!black},
  bandstyle/.style={fill=blue!20,draw=blue!60!black,thin},
}
\newcommand{\Xplane}{\draw[plane] (-1.55,-0.35) -- (0.55,-0.9) -- (1.65,0.15) -- (-0.45,0.7) -- cycle;}
\newcommand{\Xplanewide}{\draw[plane] (-2.1,-0.35) -- (0.7,-1.0) -- (2.0,0.15) -- (-0.8,0.8) -- cycle;}
\newcommand{\greyaxisat}{%
  \draw[dashed,thick] (0,0) -- (0,1.0);
  \draw[greyaxis] (0,1.0) -- (0,3.4);
  \draw (-0.07,1.0) -- (0.07,1.0) node[pos=0,left,font=\scriptsize] {$0$};
  \draw (-0.07,3.4) -- (0.07,3.4) node[pos=0,left,font=\scriptsize] {$1$};}
\newcommand{\densityat}[5]{%
  \fill[bandstyle] (0,{1.0+2.4*#4}) -- plot[smooth,domain=#4:#5,samples=30]
     ({dens(\x,#1,#2,#3)},{1.0+2.4*\x}) -- (0,{1.0+2.4*#5}) -- cycle;
  \draw[curvestyle] plot[domain=0:1,samples=80] ({dens(\x,#1,#2,#3)},{1.0+2.4*\x});}

\begin{document}
\pagestyle{myheadings}
\title{Measure-valued fractal transforms for generalized iterated function systems}
\author{Elismar R. Oliveira\thanks{Instituto de Matem\'atica e Estat\'istica, Universidade Federal do Rio Grande do Sul (UFRGS), Av. Bento Gon\c calves 9500, 91500 Porto Alegre, RS, Brazil. Email: elismar.oliveira@ufrgs.br}}
\date{December 28, 2026}
\maketitle

\begin{abstract}
La Torre and Vrscay introduced a fractal transform acting on measure-valued images, which assign to each pixel $x\in X$ a probability $\mu_x$ on a greyscale space $G$, under the assumption that each spatial map is injective. We study the case where a pixel may have many preimages, possibly a continuum. This includes non-injective iterated function systems (degree $m=1$) and generalized iterated function systems with maps $\phi_j:X^m\to X$. The distributions found on the fibre $\phi_j^{-1}(z)$ are averaged by a Markov kernel, and for $m\ge2$ they are combined through product measures, so that the transform is nonlinear. We prove existence, uniqueness and a collage estimate for the measure-valued fractal $\bar\mu$ when the spectral radius of a positive operator on $L^1$, the gain operator, is less than one. For $m=1$ this is strictly weaker than the condition of La Torre and Vrscay, even for injective maps. When the reference measure is self-similar, $\bar\mu$ is the disintegration of a Hutchinson measure of a product system on $X\times G$, and we explain what the transform gives beyond this identification. We also treat greyscale maps which are contractive on average; in this case $\bar\mu$ need not have finite first moments. Finally, we study when $\bar\mu$ is an ordinary image, $\bar\mu_x=\delta_{g(x)}$: this happens if and only if $g$ is a measurable homomorphism between the spatial and the greyscale systems, and, if the greyscale maps are injective in each variable, $\bar\mu_x$ is a Dirac measure either for almost every $x$ or for almost no $x$ (for $m=1$, under an ergodicity assumption). Examples show that already a second preimage may turn an ordinary image into a genuinely measure-valued one.
\end{abstract}

\noindent\textbf{Keywords:} measure-valued images; generalized iterated function systems; fractal transform; disintegration of measures; Monge--Kantorovich metric; zero--one law.

\noindent\textbf{MSC 2020:} 28A80, 47H10, 60B10, 68U10.

\section{Introduction}

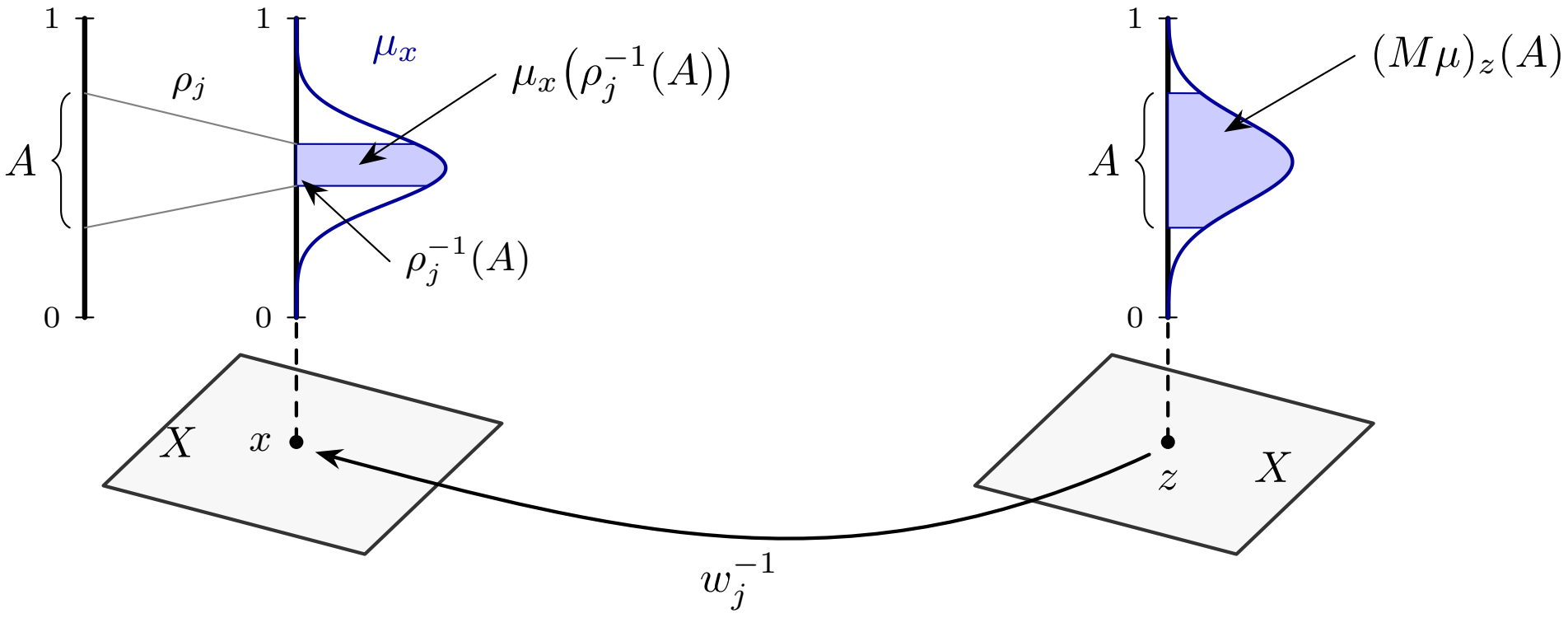
\begin{figure}[h!]
\centering
\begin{tikzpicture}
\begin{scope}
\Xplane
\node at (-0.95,0.0) {$X$};
\fill (0,0) circle (1.6pt) node[left=2pt,font=\small] {$x$};
\greyaxisat
\densityat{0.5}{0.17}{1.2}{0.44}{0.58}
\node[blue!60!black] at (0.8,3.15) {$\mu_x$};
\draw[greyaxis] (-1.7,1.0) -- (-1.7,3.4);
\draw (-1.77,1.0) -- (-1.63,1.0) node[pos=0,left,font=\scriptsize] {$0$};
\draw (-1.77,3.4) -- (-1.63,3.4) node[pos=0,left,font=\scriptsize] {$1$};
\draw[thin,gray] (-1.7,{1.0+2.4*0.3}) -- (0,{1.0+2.4*0.44});
\draw[thin,gray] (-1.7,{1.0+2.4*0.75}) -- (0,{1.0+2.4*0.58});
\draw[decorate,decoration={brace,amplitude=4pt}] (-1.82,{1.0+2.4*0.3}) -- (-1.82,{1.0+2.4*0.75}) node[midway,left=4pt] {$A$};
\node[font=\small] at (-0.85,2.85) {$\rho_j$};
\draw[<-] (0.04,{1.0+2.4*0.46}) -- (0.75,1.45) node[right,font=\small] {$\rho_j^{-1}(A)$};
\draw[<-] (0.5,{1.0+2.4*0.51}) -- (1.6,2.95) node[right] {$\mu_x\big(\rho_j^{-1}(A)\big)$};
\end{scope}
\begin{scope}[shift={(7.0,0)}]
\Xplane
\node at (0.85,-0.2) {$X$};
\fill (0,0) circle (1.6pt) node[below=3pt] {$z$};
\greyaxisat
\densityat{0.52}{0.2}{1.0}{0.3}{0.75}
\draw[decorate,decoration={brace,amplitude=4pt}] (-0.12,{1.0+2.4*0.3}) -- (-0.12,{1.0+2.4*0.75}) node[midway,left=4pt] {$A$};
\draw[<-] (0.45,{1.0+2.4*0.62}) -- (1.5,3.1) node[right] {$(M\mu)_z(A)$};
\end{scope}
\draw[->,thick] (6.85,-0.1) to[out=205,in=-15] node[midway,below] {$w_j^{-1}$} (0.15,-0.08);
\end{tikzpicture}
\caption{The $j$-th term of the transform \eqref{eq:LTV}: the pixel $z$ has the single preimage $x=w_j^{-1}(z)$, and the mass that $(M\mu)_z$ gives to a set $A$ of grey levels is computed from $\mu_x(\rho_j^{-1}(A))$.}\label{fig:LTV}
\end{figure}

Iterated function systems (IFS) \cite{Hutchinson,Barnsley} and their generalized fractal transforms \cite{FV,KLMV} provide a unified framework for the fractal approximation of sets, measures, functions and fuzzy sets \cite{CFMV}. La Torre and Vrscay \cite{MR2671942} (see also \cite{LVEB}) consider \emph{measure-valued images}: measurable maps $\mu:X\to\Pp([0,1])$, $x\mapsto \mu_x$, where $X=[0,1]^n$ is the pixel space and $\mu_x$ is a probability distribution of grey levels. The space $\Y$ of such images is complete for the metric $\dY(\mu,\nu)=\int_X\dMK(\mu_x,\nu_x)\,dx$, where $\dMK$ is the Monge--Kantorovich metric. For $X=[0,1]$, given
\begin{enumerate}
\item[1)] affine one-to-one contractions $w_j(x)=s_jx+t_j$ with $\bigcup_jw_j(X)=X$,
\item[2)] greyscale maps $\rho_j:[0,1]\to[0,1]$ which are $a_j$-Lipschitz,
\item[3)] measurable $p_j(z)\ge0$, vanishing outside $w_j(X)$, with $\sum_jp_j(z)=1$,
\end{enumerate}
they define the fractal transform (Figure~\ref{fig:LTV})
\begin{equation}\label{eq:LTV}
(M\mu)_z=\sum_jp_j(z)\,(\rho_j)\pf \mu_{w_j^{-1}(z)},\qquad\text{i.e.}\qquad (M\mu)_z(A)=\sum_jp_j(z)\,\mu_{w_j^{-1}(z)}\big(\rho_j^{-1}(A)\big),
\end{equation}
and prove that $M$ is a contraction of $(\Y,\dY)$ whenever
\begin{equation}\label{eq:LTVcond}
\sum_j|s_j|\,a_j\sup_zp_j(z)<1 .
\end{equation}

\paragraph{Many preimages.} In \eqref{eq:LTV} each pixel $z$ has at most one preimage under $w_j$, and the distribution found there is simply transported. We remove this restriction and consider maps $\phi_j:X^m\to X$, $m\ge1$. For $m=1$ these are the maps of an IFS, not assumed injective; for $m\ge2$ they are the maps of a \emph{generalized iterated function system} (GIFS) in the sense of Mihail and Miculescu \cite{MM2008,MM2010}, for which the fibre $\phi_j^{-1}(z)\subseteq X^m$ is typically a continuum. The points of the fibre are the possible $m$-tuples of \emph{parents} of $z$. For instance, if $X=[0,1]$ and $\phi(x,y)=\frac{x+y}2$, the pairs of parents of $z$ form the segment $x+y=2z$ of the unit square. We have to say how these parents are weighted. To this end we choose a probability $\kappa_j(z,\cdot)$ on the fibre, depending measurably on $z$, and define
\begin{equation}\label{eq:T-intro}
\T(\mu)_z=\sum_jp_j(z)\int_{X^m}(\rho_j)\pf\big(\mu_{x_1}\otimes\cdots\otimes \mu_{x_m}\big)\,\kappa_j(z,dx),
\end{equation}
where $\rho_j$ is now a map of $m$ grey levels; see Figure~\ref{fig:GIFS} below. For $m\ge2$ the distributions of the parents enter through a \emph{product} of measures, and the transform is not affine in $\mu$. This is the main difference from the multiparent coding of \cite{LVEB}, where the contributions of several parents are combined in a convex combination.

\paragraph{Results.} The spatial maps are only assumed to be Borel, $X$ is a Polish space with a probability measure $\lambda$, and the greyscale space $G$ is a complete separable metric space, not necessarily compact.
\begin{enumerate}
\item[(1)] \emph{Existence} (Theorem~\ref{thm:main}). The distances $\dMK(\T(\mu)_z,\T(\nu)_z)$ are controlled by a positive linear operator $\Rr$ on $L^1(\lambda)$. If its spectral radius is less than one, then $\T$ has a unique fixed point $\bar \mu$, all iterates converge to it, and a collage estimate holds. For injective maps this improves \eqref{eq:LTVcond} to $\esssup_x\sum_j|s_j|a_jp_j(w_j(x))<1$ (Corollary~\ref{cor:LTV}). For example, for two maps of slope $\frac23$ and $a_1=a_2=a$, \eqref{eq:LTVcond} may require $a<\frac34$ where $a<1$ is enough (Example~\ref{ex:strict}).
\item[(2)] \emph{Contraction on average} (Theorem~\ref{thm:average}). For $m=1$ and a self-similar $\lambda$ with probabilities $q_j$, it is enough that $\sum_jq_j\log a_j<0$, so that some of the $\rho_j$ may be expanding. The fixed point is then found in the space of images for the metric $d_G^\varepsilon$ on $G$, with $\varepsilon>0$ small, and it may fail to have finite first moments (Remark~\ref{rem:moments}).
\item[(3)] \emph{Lifting} (Theorem~\ref{thm:lift}). For self-similar $\lambda$, $\bar \mu$ is the disintegration of a Hutchinson measure of the product system $(\phi_j,\rho_j)$ on $X\times G$.
\item[(4)] \emph{Deterministic or random} (Theorems~\ref{thm:det} and~\ref{thm:zeroone}). The fractal $\bar \mu$ is an ordinary image $x\mapsto\delta_{g(x)}$ if and only if $g(\phi_j(x_1,\dots,x_m))=\rho_j(g(x_1),\dots,g(x_m))$ almost everywhere. If each $\rho_j$ is injective in each variable, then $\bar \mu_x$ is a Dirac measure for almost every $x$ or for almost no $x$. For $m\ge2$ this holds for all canonical systems (Section~\ref{sec:selfsimilar}); for $m=1$ it requires ergodicity.
\end{enumerate}

\paragraph{Relation to known results.} By (3), if $\lambda$ is self-similar and all the maps are contractions, the existence of $\bar \mu$ can also be deduced from the theory of Hutchinson measures of GIFS \cite{Mihail2009,MM2009,Strobin2020}. We make this explicit, because it shows which part of the theory is specific to images: the $\phi_j$ need not be continuous, the weights $p_j$ need not come from a self-similar measure, convergence holds in $\dY$, which is strictly stronger than weak convergence on $X\times G$ (Remark~\ref{rem:beyond}), and the questions in (4) concern the conditional measures and not the Hutchinson measure itself. The idea behind the zero--one law in (4) is, to some extent, known in the context of branching processes; see Remark~\ref{rem:known}. The metric $\dY$ is a special case, for the product $X\times G$, of the disintegrated Monge--Kantorovich metrics on fibre bundles of Kitagawa and Takatsu \cite{KT}, who proved completeness in a general setting; we include a short direct proof. For $m=1$ and countable fibres, \eqref{eq:T-intro} can be rewritten as \eqref{eq:LTV} with countably many injective branches (Proposition~\ref{prop:branches}). Hence for IFS the essentially new cases are those with uncountable fibres, whereas for $m\ge2$ the transform is of a different nature.

\paragraph{Notation.}
$(X,\lambda)$ is the pixel space with its a priori measure; $(G,d_G)$ is the greyscale space, with a base point $t_0$; $\mu,\nu$ are images, with values $\mu_x,\nu_x\in\PG$, and $\bar\mu$ is the measure-valued fractal; $\xi,\zeta$ denote generic probabilities on $G$; $\phi_j$ are the spatial maps, of degree $m$, and $\rho_j$ the greyscale maps, with Lipschitz constants $a_{j,1},\dots,a_{j,m}$; $p_j$ are place-dependent probabilities, $\kappa_j$ preimage kernels, $\Pi_j$ their genealogy measures and $h_{j,i}$ the densities of the marginals of $\Pi_j$; $\Rr$ is the gain operator and $\Lambda$ its norm; $q_j$ are the probabilities of a self-similar measure and $\sigma_j=(\phi_j)\pf\lambda^{\otimes m}$.

\paragraph{Organization of the paper.} Section~\ref{sec:background} collects the background on Markov kernels and on the Monge--Kantorovich metric, and introduces the space of images. In Section~\ref{sec:transform} we define the fractal transform and the gain operator, and prove the existence theorem. Section~\ref{sec:selfsimilar} deals with self-similar reference measures and with contraction on average, and Section~\ref{sec:lift} with the lifting to $X\times G$. In Section~\ref{sec:det} we study when the measure-valued fractal is an ordinary image, and give examples. Section~\ref{sec:final} contains some open questions.

\section{Background}\label{sec:background}

The transform \eqref{eq:T-intro} is built from four operations: pushing a measure forward by a map, taking products of measures, choosing a random point in a fibre, and averaging measures. This section collects what we need about them. The guiding question is always the same: how does the operation behave with respect to the Monge--Kantorovich distance, and is the result measurable in the pixel? At the end of the section we introduce the space of images on which the transform acts.

\subsection{Conventions}

All spaces are Polish (separable and completely metrizable) with their Borel $\sigma$-algebras $\B(\cdot)$, and $\Pp(E)$ is the set of Borel probabilities on $E$. For separable metric spaces, $\B(E_1\times E_2)$ is generated by the rectangles $B_1\times B_2$; hence a map into a (finite or countable) product is Borel if and only if its components are. We use the $\pi$--$\lambda$ theorem: a family of sets which contains the whole space, is closed under complements and countable disjoint unions, and contains a family $\mathcal{C}$ closed under finite intersections, contains the $\sigma$-algebra generated by $\mathcal{C}$.

For a Borel map $T:E\to F$ and a finite measure $\eta$ on $E$, $T\pf\eta(B)=\eta(T^{-1}(B))$ is the push-forward, and
\begin{equation}\label{eq:change}
\int_Fg\,d(T\pf\eta)=\int_Eg\circ T\,d\eta
\end{equation}
for every Borel $g\ge0$. For measures $\eta,\eta'$ on $E$, $\eta\le\eta'$ means $\eta(B)\le\eta'(B)$ for all Borel $B$. For a Borel function $p\ge0$, $p\,\eta$ is the measure $B\mapsto\int_Bp\,d\eta$. On $X^m$ we write $x=(x_1,\dots,x_m)$, $\pr_i(x)=x_i$, and $\eta^{\otimes m}$ for the $m$-fold product measure.

\subsection{Markov kernels and disintegration}

To average over the parents of a pixel $z$ we need a probability on the fibre of $z$, and this probability must depend on $z$ in a measurable way, since the result of the averaging has to be again an image. Markov kernels are the precise form of such a choice. We first recall how to integrate with respect to them, and then the disintegration theorem, which provides the kernels that we shall regard as canonical.

A \emph{Markov kernel} from $Z$ to $\Omega$ is a map $\kappa:Z\times\B(\Omega)\to[0,1]$ such that $\kappa(z,\cdot)\in\Pp(\Omega)$ for all $z$ and $z\mapsto\kappa(z,E)$ is Borel for all $E$.

\begin{lemma}\label{lem:kernel}
Let $\kappa$ be a Markov kernel from $Z$ to $\Omega$.
\begin{enumerate}
\item[(a)] For every Borel $F:Z\times\Omega\to[0,\infty]$, the function $z\mapsto\int_\Omega F(z,\omega)\,\kappa(z,d\omega)$ is Borel.
\item[(b)] If $\theta$ is a finite measure on $Z$, then $\Pi(E)=\int_Z\kappa(z,E)\,\theta(dz)$ is a measure on $\Omega$ of total mass $\theta(Z)$, and for every Borel $g:\Omega\to[0,\infty]$
\begin{equation}\label{eq:kernel-int}
\int_\Omega g\,d\Pi=\int_Z\Big(\int_\Omega g\,d\kappa(z,\cdot)\Big)\theta(dz).
\end{equation}
\end{enumerate}
\end{lemma}
\begin{proof}
(a) Let $\mathcal{E}$ be the family of Borel sets $S\subseteq Z\times\Omega$, with sections $S_z=\{\omega:(z,\omega)\in S\}$, such that $z\mapsto\kappa(z,S_z)$ is Borel. If $S=B\times E$ then $\kappa(z,S_z)=\one_B(z)\kappa(z,E)$ is Borel, so $\mathcal{E}$ contains the rectangles. It is closed under complements, since $\kappa(z,(S^c)_z)=1-\kappa(z,S_z)$, and under countable disjoint unions, since then $\kappa(z,S_z)$ is the sum of the corresponding series. By the $\pi$--$\lambda$ theorem $\mathcal{E}=\B(Z\times\Omega)$, which is (a) for indicators. It extends to nonnegative simple functions by linearity and to nonnegative Borel functions by monotone convergence.

(b) If $E=\bigcup_iE_i$ is a disjoint union, then $\kappa(z,E)=\sum_i\kappa(z,E_i)$ and monotone convergence gives $\Pi(E)=\sum_i\Pi(E_i)$. Moreover $\Pi(\Omega)=\int1\,d\theta$. Formula \eqref{eq:kernel-int} is the definition of $\Pi$ for $g=\one_E$, and it extends by linearity and monotone convergence.
\end{proof}

Given a probability $\eta$ on $\Omega$ and a map $\phi:\Omega\to Z$, we would like to restrict $\eta$ to a fibre $\phi^{-1}(z)$ and normalize it. This is possible when the fibre has positive measure. In the situations of interest here the fibres are usually null sets, and the elementary formula for the conditional probability has the form $0/0$. The next theorem says that the conditional measures nevertheless exist, simultaneously for almost all fibres.

\begin{theorem}[Disintegration {\cite[Theorem~5.3.1]{AGS}}]\label{thm:disint}
Let $\Omega,Z$ be Polish, $\eta\in\Pp(\Omega)$, $\phi:\Omega\to Z$ Borel and $\sigma=\phi\pf\eta$. There is a Markov kernel $\kappa$ from $Z$ to $\Omega$ with
\begin{enumerate}
\item[(i)] $\kappa(z,\phi^{-1}(z))=1$ for $\sigma$-a.e. $z$;
\item[(ii)] $\eta(E)=\int_Z\kappa(z,E)\,\sigma(dz)$ for every Borel $E\subseteq\Omega$.
\end{enumerate}
Two such kernels coincide for $\sigma$-a.e. $z$. We call $\kappa$ the disintegration of $\eta$ along $\phi$.
\end{theorem}

In (i), $z\mapsto\kappa(z,\phi^{-1}(z))$ is Borel by Lemma~\ref{lem:kernel}\,(a), because $\{(z,\omega):\phi(\omega)=z\}$ is a Borel set (the preimage of the diagonal of $Z\times Z$ by the Borel map $(z,\omega)\mapsto(z,\phi(\omega))$).

\subsection{The Monge--Kantorovich metric}

The values of our images are probabilities on the greyscale space, and we need a distance between them. The Monge--Kantorovich metric, also known as the Wasserstein distance of order one, is the natural choice, because it takes into account the distance between grey levels: two Dirac measures $\delta_s$ and $\delta_t$ are close when $s$ and $t$ are close, so that ordinary images are compared as usual. We do not assume that $G$ is bounded, since this would exclude greyscale maps such as affine maps of $\R$, and for this reason we work with probabilities with finite first moment.

Let $(G,d_G)$ be a complete separable metric space and fix $t_0\in G$. Let $\PG$ be the set of $\xi\in\Pp(G)$ with $\int d_G(t,t_0)\,\xi(dt)<\infty$; it does not depend on $t_0$. For $\xi,\zeta\in\PG$ put
$$\dMK(\xi,\zeta)=\sup_{f\in\Lip_1(G)}\Big[\int_Gf\,d\xi-\int_Gf\,d\zeta\Big]=\min_\pi\int_{G\times G}d_G(s,t)\,\pi(ds,dt),$$
where $\Lip_1(G)$ is the set of $1$-Lipschitz functions $f:G\to\R$ and $\pi$ runs over the \emph{couplings} of $\xi$ and $\zeta$, i.e. the probabilities on $G\times G$ with marginals $\xi$ and $\zeta$. We use the following facts \cite[Chapters 4--6]{Villani}: the two expressions coincide and the minimum is attained; $(\PG,\dMK)$ is a complete separable metric space; convergence in $\dMK$ implies weak convergence. If $G$ is bounded then $\PG=\Pp(G)$ and $\dMK\le\diam(G)$. Note also that
\begin{equation}\label{eq:dirac}
\dMK(\xi,\delta_{t})=\int_Gd_G(s,t)\,\xi(ds),\qquad\dMK(\delta_s,\delta_t)=d_G(s,t),
\end{equation}
because $\xi\otimes\delta_t$ is the only coupling of $\xi$ and $\delta_t$.

Images will be measurable maps with values in $\PG$. In practice it is easy to check that the number $\xi_\omega(A)$ depends measurably on $\omega$ for each fixed set $A$, whereas the distance estimates require measurability with respect to the metric $\dMK$. The next lemma says that the two notions agree.

\begin{lemma}\label{lem:meas}
A map $\omega\mapsto\xi_\omega$ from a measurable space $\Omega$ to $(\PG,\dMK)$ is measurable if and only if $\omega\mapsto\xi_\omega(A)$ is measurable for every Borel $A\subseteq G$.
\end{lemma}
\begin{proof}
Let $\mathcal{E}$ be the $\sigma$-algebra on $\PG$ generated by the maps $e_A(\xi)=\xi(A)$. We show that $\mathcal{E}=\B(\PG)$.

\emph{$\mathcal{E}\subseteq\B(\PG)$.} For an open $O\subsetneq G$ let $f_k(t)=\min\{1,k\,d_G(t,G\setminus O)\}$. Since $f_k$ is $k$-Lipschitz, $|\int f_kd\xi-\int f_kd\zeta|\le k\,\dMK(\xi,\zeta)$, so $\xi\mapsto\int f_k\,d\xi$ is continuous. As $f_k\uparrow\one_O$, $e_O=\sup_k\int f_k\,d(\cdot)$ is Borel. The family of $A$ for which $e_A$ is Borel contains the open sets and is closed under complements and countable disjoint unions; by the $\pi$--$\lambda$ theorem it is $\B(G)$.

\emph{$\B(\PG)\subseteq\mathcal{E}$.} Let $\{t_k\}_{k\ge1}$ be dense in $G$ and let $\mathcal{F}$ be the countable family of the functions $t\mapsto\min_{k\le n}\big(r_k+d_G(t,t_k)\big)$ with $n\ge1$ and $r_k\in\mathbb{Q}$, which are $1$-Lipschitz. We claim that
\begin{equation}\label{eq:countable}
\dMK(\xi,\zeta)=\sup_{g\in\mathcal{F}}\Big[\int g\,d\xi-\int g\,d\zeta\Big].
\end{equation}
Let $f\in\Lip_1(G)$. By density $f(t)=\inf_k\big(f(t_k)+d_G(t,t_k)\big)$. Choose $r^n_k\in\mathbb{Q}$ with $|r^n_k-f(t_k)|<1/n$ and let $g_n(t)=\min_{k\le n}(r^n_k+d_G(t,t_k))$. Then $|g_n(t)-\min_{k\le n}(f(t_k)+d_G(t,t_k))|\le1/n$, so $g_n\to f$ pointwise. Since $|g_n(t)-g_n(t_0)|\le d_G(t,t_0)$, which is integrable for $\xi$ and $\zeta$, dominated convergence gives
$$\int g_nd\xi-\int g_nd\zeta=\int(g_n-g_n(t_0))d\xi-\int(g_n-g_n(t_0))d\zeta\longrightarrow\int fd\xi-\int fd\zeta,$$
which proves \eqref{eq:countable}. For $g\in\mathcal{F}$, $\xi\mapsto\int g\,d\xi$ is $\mathcal{E}$-measurable (approximate $g^\pm$ by simple functions). Hence, for fixed $\zeta$, $\xi\mapsto\dMK(\xi,\zeta)$ is $\mathcal{E}$-measurable, and the open balls belong to $\mathcal{E}$. Since $\PG$ is separable, every open set is a countable union of open balls, so it belongs to $\mathcal{E}$.
\end{proof}

The next two lemmas are the basic estimates of the paper. The first one concerns averages: it says that the distance between two averages is at most the average of the distances. It will be applied to the averages over the parents of a pixel and over the index $j$.

\begin{lemma}[Mixtures]\label{lem:mix}
Let $\theta$ be a probability on a measurable space $\Omega$ and let $\omega\mapsto\xi_\omega,\zeta_\omega\in\PG$ be measurable, with $\int\dMK(\xi_\omega,\delta_{t_0})\,\theta(d\omega)<\infty$ and the same for $\zeta$. Then $\bar\xi(A)=\int\xi_\omega(A)\,\theta(d\omega)$ defines an element $\bar\xi=:\int\xi_\omega\,\theta(d\omega)$ of $\PG$, $\int f\,d\bar\xi=\int(\int f\,d\xi_\omega)\,\theta(d\omega)$ for every Borel $f\ge0$ and every $f\in\Lip_1(G)$, and
$$\dMK\Big(\int\xi_\omega\,\theta(d\omega),\int\zeta_\omega\,\theta(d\omega)\Big)\le\int\dMK(\xi_\omega,\zeta_\omega)\,\theta(d\omega).$$
\end{lemma}
\begin{proof}
Countable additivity of $\bar\xi$ follows from monotone convergence, and $\bar\xi(G)=1$. The formula for $\int f\,d\bar\xi$ holds for indicators, hence for all Borel $f\ge0$. With $f=d_G(\cdot,t_0)$ and \eqref{eq:dirac} it gives $\int d_G(t,t_0)\,\bar\xi(dt)=\int\dMK(\xi_\omega,\delta_{t_0})\,\theta(d\omega)<\infty$, so $\bar\xi\in\PG$. For $f\in\Lip_1(G)$ we have $|f|\le|f(t_0)|+d_G(\cdot,t_0)$, which is integrable, and the formula follows by applying it to $f^+$ and $f^-$.

The function $\omega\mapsto\dMK(\xi_\omega,\zeta_\omega)$ is measurable, since $\omega\mapsto(\xi_\omega,\zeta_\omega)$ is measurable into $\PG\times\PG$ and $\dMK$ is continuous. For $f\in\Lip_1(G)$,
$$\int f\,d\bar\xi-\int f\,d\bar\zeta=\int\Big(\int f\,d\xi_\omega-\int f\,d\zeta_\omega\Big)\theta(d\omega)\le\int\dMK(\xi_\omega,\zeta_\omega)\,\theta(d\omega),$$
and we take the supremum over $f$.
\end{proof}

The second one concerns the combination of the grey levels of $m$ parents. If the grey levels are drawn independently and combined by a Lipschitz map $\rho$, then the law of the result depends on the laws of the parents in a Lipschitz way, with the same constants.

\begin{lemma}[Products]\label{lem:product}
Let $\rho:G^m\to G$ satisfy $d_G(\rho(s),\rho(s'))\le\sum_{i=1}^ma_i\,d_G(s_i,s'_i)$. Then for $\xi_i,\zeta_i\in\PG$, $\rho\pf(\xi_1\otimes\cdots\otimes\xi_m)\in\PG$ and
$$\dMK\big(\rho\pf(\xi_1\otimes\cdots\otimes\xi_m),\rho\pf(\zeta_1\otimes\cdots\otimes\zeta_m)\big)\le\sum_{i=1}^ma_i\,\dMK(\xi_i,\zeta_i).$$
\end{lemma}
\begin{proof}
The inequality $d_G(\rho(s),t_0)\le d_G(\rho(t_0,\dots,t_0),t_0)+\sum_ia_i\,d_G(s_i,t_0)$ shows that $\rho\pf(\xi_1\otimes\cdots\otimes\xi_m)$ has finite first moment. Let $\pi_i$ be a coupling of $\xi_i$ and $\zeta_i$ with $\int d_G\,d\pi_i=\dMK(\xi_i,\zeta_i)$, and let $(S_i,S'_i)$, $i=1,\dots,m$, be independent random pairs with laws $\pi_i$. Then $S=(S_1,\dots,S_m)$ has law $\xi_1\otimes\cdots\otimes\xi_m$ and $S'=(S'_1,\dots,S'_m)$ has law $\zeta_1\otimes\cdots\otimes\zeta_m$. The law of $(\rho(S),\rho(S'))$ is therefore a coupling of the two measures in the statement, and
$$\mathbb{E}\,d_G(\rho(S),\rho(S'))\le\sum_ia_i\,\mathbb{E}\,d_G(S_i,S'_i)=\sum_ia_i\,\dMK(\xi_i,\zeta_i).$$
The left-hand side is an upper bound for the distance between the two measures, because $\dMK$ is a minimum over couplings.
\end{proof}

\subsection{The space of images}

We can now define the objects on which the fractal transform acts. The distance between two images is the average over the pixels, with respect to a reference measure $\lambda$, of the distances between their values. In particular images are identified when they coincide almost everywhere, and this identification is the reason for some of the assumptions in Section~\ref{sec:transform}. The completeness of the space, proved below, is what allows us to obtain the measure-valued fractal as a limit of iterates.

\begin{figure}[h!]
\centering
\begin{tikzpicture}
\Xplane
\node at (0.85,-0.2) {$X$};
\fill (0,0) circle (1.6pt) node[below left] {$x$};
\greyaxisat
\densityat{0.55}{0.17}{1.2}{0.48}{0.62}
\node[blue!60!black] at (0.75,3.1) {$\mu_x$};
\draw[decorate,decoration={brace,amplitude=4pt}] (-0.12,{1.0+2.4*0.48}) -- (-0.12,{1.0+2.4*0.62}) node[midway,left=4pt] {$A$};
\draw[<-] (0.6,{1.0+2.4*0.55}) -- (1.9,2.9) node[right] {$\mu_x(A)$};
\end{tikzpicture}
\caption{A measure-valued image, for $G=[0,1]$: to each pixel $x$ corresponds a probability $\mu_x$ on the greyscale space, drawn here through its density.}\label{fig:image}
\end{figure}
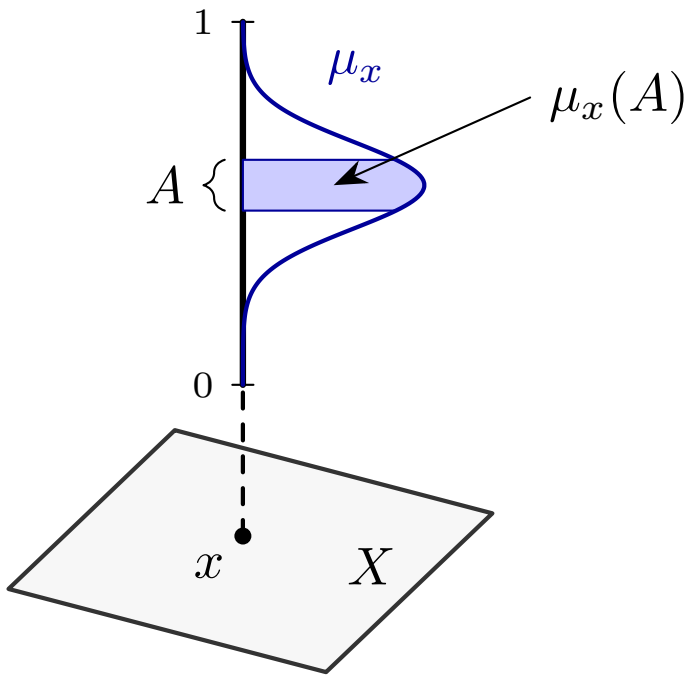

Let $X$ be a Polish space and $\lambda\in\Pp(X)$. A \emph{measure-valued image} is a Borel map $\mu:X\to\PG$, $x\mapsto \mu_x$ (Figure~\ref{fig:image}). Let $\Y$ be the set of images with $\int_X\dMK(\mu_x,\delta_{t_0})\,\lambda(dx)<\infty$, two images being identified when they coincide $\lambda$-a.e., and
$$\dY(\mu,\nu)=\int_X\dMK(\mu_x,\nu_x)\,\lambda(dx).$$
The integrand is Borel, as in the proof of Lemma~\ref{lem:mix}, and $\dY(\mu,\nu)<\infty$ by the triangle inequality. If $G$ is bounded the integrability condition is void. An ordinary image is a Borel map $g:X\to G$, identified with $x\mapsto\delta_{g(x)}$.

\begin{theorem}\label{thm:complete}
$(\Y,\dY)$ is a complete metric space.
\end{theorem}
\begin{proof}
\emph{Metric.} Symmetry and the triangle inequality follow by integration from those of $\dMK$. If $\dY(\mu,\nu)=0$ then $\dMK(\mu_x,\nu_x)=0$ for a.e. $x$, so $\mu=\nu$ in $\Y$.

\emph{Completeness.} Let $(\mu^n)$ be a Cauchy sequence, with fixed representatives, and choose $n_1<n_2<\cdots$ such that $\dY(\mu^n,\mu^{n'})<2^{-k}$ for $n,n'\ge n_k$. By monotone convergence the function $H(x)=\sum_k\dMK(\mu^{n_{k+1}}_x,\mu^{n_k}_x)$ satisfies $\int H\,d\lambda\le\sum_k2^{-k}=1$, so the Borel set $X_0=\{H<\infty\}$ has $\lambda(X_0)=1$. For $x\in X_0$ the sequence $(\mu^{n_k}_x)_k$ is Cauchy, since $\dMK(\mu^{n_i}_x,\mu^{n_k}_x)\le\sum_{l\ge k}\dMK(\mu^{n_{l+1}}_x,\mu^{n_l}_x)$ for $i>k$, and it converges to some $\mu_x\in\PG$ because $\PG$ is complete. Put $\mu_x=\delta_{t_0}$ for $x\notin X_0$. A pointwise limit of Borel maps into a metric space is Borel, so $\mu$ is Borel. By Fatou's lemma,
$$\dY(\mu^{n_k},\mu)=\int_{X_0}\lim_i\dMK(\mu^{n_k}_x,\mu^{n_i}_x)\,\lambda(dx)\le\liminf_i\dY(\mu^{n_k},\mu^{n_i})\le2^{-k}.$$
In particular $\int\dMK(\mu_x,\delta_{t_0})\,d\lambda\le2^{-k}+\int\dMK(\mu^{n_k}_x,\delta_{t_0})\,d\lambda<\infty$, so $\mu\in\Y$, and $\mu^{n_k}\to \mu$. A Cauchy sequence with a convergent subsequence converges.
\end{proof}

\section{The fractal transform}\label{sec:transform}

In this section we define the transform and prove the main existence theorem. The section is organized around one idea: the distance between $\T(\mu)$ and $\T(\nu)$ at a pixel $z$ is controlled by the distances between $\mu$ and $\nu$ at the parents of $z$. This is a statement about functions on $X$, and it is encoded in a positive linear operator, the gain operator $\Rr$. The nonlinear problem for $\T$ is thus reduced to the behaviour of the powers of $\Rr$.

\subsection{Systems with preimage kernels}

We first fix the data. As in \eqref{eq:LTV}, there are spatial maps $\phi_j$, greyscale maps $\rho_j$ and place-dependent probabilities $p_j$, which give the probability that a pixel $z$ is regarded as a child produced by $\phi_j$. The new ingredient is the kernel $\kappa_j$, which tells how the parents of $z$ are chosen in the fibre $\phi_j^{-1}(z)$. If $m=1$ and $\phi_j$ is injective there is nothing to choose, and $\kappa_j(z,\cdot)$ is the Dirac measure at $\phi_j^{-1}(z)$. In general there are many possible choices, and some of them are not compatible with the identification of images which coincide almost everywhere. To describe the admissible ones we follow the parents instead of the children: when $z$ varies over $X$, its randomly chosen parents have a certain distribution on $X^m$, the genealogy measure, and this distribution should not be concentrated on null sets.

\begin{definition}\label{def:system}
Let $m\ge1$ and let $\J$ be a finite or countable index set. A \emph{measure-valued system} of degree $m$ on $(X,\lambda)$ with greyscale space $G$ is a family $(\phi_j,p_j,\kappa_j,\rho_j)_{j\in\J}$ such that:
\begin{enumerate}
\item[(A1)] $\phi_j:X^m\to X$ and $p_j:X\to[0,1]$ are Borel, and $\sum_jp_j=1$ $\lambda$-a.e.;
\item[(A2)] $\kappa_j$ is a Markov kernel from $X$ to $X^m$ with $\kappa_j(z,\phi_j^{-1}(z))=1$ for $p_j\lambda$-a.e. $z$ (a \emph{preimage kernel}), and the marginals of its \emph{genealogy measure}
$$\Pi_j(E)=\int_X\kappa_j(z,E)\,p_j(z)\,\lambda(dz),\qquad E\in\B(X^m),$$
are absolutely continuous: $(\pr_i)\pf\Pi_j=h_{j,i}\,\lambda$, $i=1,\dots,m$;
\item[(A3)] $\rho_j:G^m\to G$ satisfies $d_G(\rho_j(s),\rho_j(s'))\le\sum_{i=1}^ma_{j,i}\,d_G(s_i,s'_i)$, and
$$\Lambda:=\|\eta\|_{L^\infty(\lambda)}<\infty,\qquad\eta:=\sum_{j\in\J}\sum_{i=1}^ma_{j,i}\,h_{j,i};$$
\item[(A4)] $\sum_j\big(\int p_j\,d\lambda\big)\,d_G\big(\rho_j(t_0,\dots,t_0),t_0\big)<\infty$.
\end{enumerate}
\end{definition}

Condition (A4) is void if $\J$ is finite or $G$ is bounded. The measure $\Pi_j$ is the law of the parents when a child $z$ is drawn from $p_j\lambda$ and its parents from $\kappa_j(z,\cdot)$; it is a measure of mass $\int p_j\,d\lambda$. The density $h_{j,i}(x)$ measures how intensively the pixel $x$ is used as $i$-th parent by the map $\phi_j$, and $\eta(x)$ is the total influence of $x$ on its children, each use being weighted with the corresponding Lipschitz constant. We fix nonnegative Borel versions of the $h_{j,i}$. Neither their choice nor a change of $\kappa_j$ on a $p_j\lambda$-null set affects $\Pi_j$ and $\Lambda$ or, up to null sets, the operators defined below. If $\J$ is infinite, the convergence of the series below follows from (A1), (A3) and (A4). By (A2),
\begin{equation}\label{eq:zphi}
\phi_j(x)=z\quad\text{for }\kappa_j(z,\cdot)\text{-a.e. }x\text{ and }p_j\lambda\text{-a.e. }z .
\end{equation}
The absolute continuity in (A2) is what makes the transform well defined on classes of images. Images are only defined up to null sets, and the fibre $\phi_j^{-1}(z)$ is usually a null set of $X^m$. If $(\pr_i)\pf\Pi_j$ charged a $\lambda$-null set $Q$, changing $\mu$ on $Q$ would not change its class but would change the average of $\mu_{x_i}$ over the fibres of a set of pixels $z$ of positive measure. For example, let $X=[0,1]$ with the Lebesgue measure $\lambda$, $m=2$, and let $\phi(x,y)=x$ be the only map, with $p=1$. If every pixel $z$ has the parents $(z,0)$, i.e.\ $\kappa(z,\cdot)=\delta_{(z,0)}$, then the second marginal of $\Pi$ is $\delta_0$, and \eqref{eq:T-intro} becomes $\rho\pf(\mu_z\otimes\mu_0)$, which depends on the value of $\mu$ at a single point. If instead the second parent is chosen at random, i.e.\ $\kappa(z,\cdot)=\delta_z\otimes\lambda$, then (A2) holds with $h_1=h_2=1$.

With these data the transform is defined as announced in the Introduction: at each pixel we average, over the index $j$ and over the parents, the distributions obtained by combining the grey levels of the parents.

\begin{definition}\label{def:T}
The \emph{fractal transform} of the system is
\begin{equation}\label{eq:T}
\T(\mu)_z=\sum_{j\in\J}p_j(z)\int_{X^m}(\rho_j)\pf\big(\mu_{x_1}\otimes\cdots\otimes \mu_{x_m}\big)\,\kappa_j(z,dx),\qquad \mu\in\Y .
\end{equation}
\end{definition}

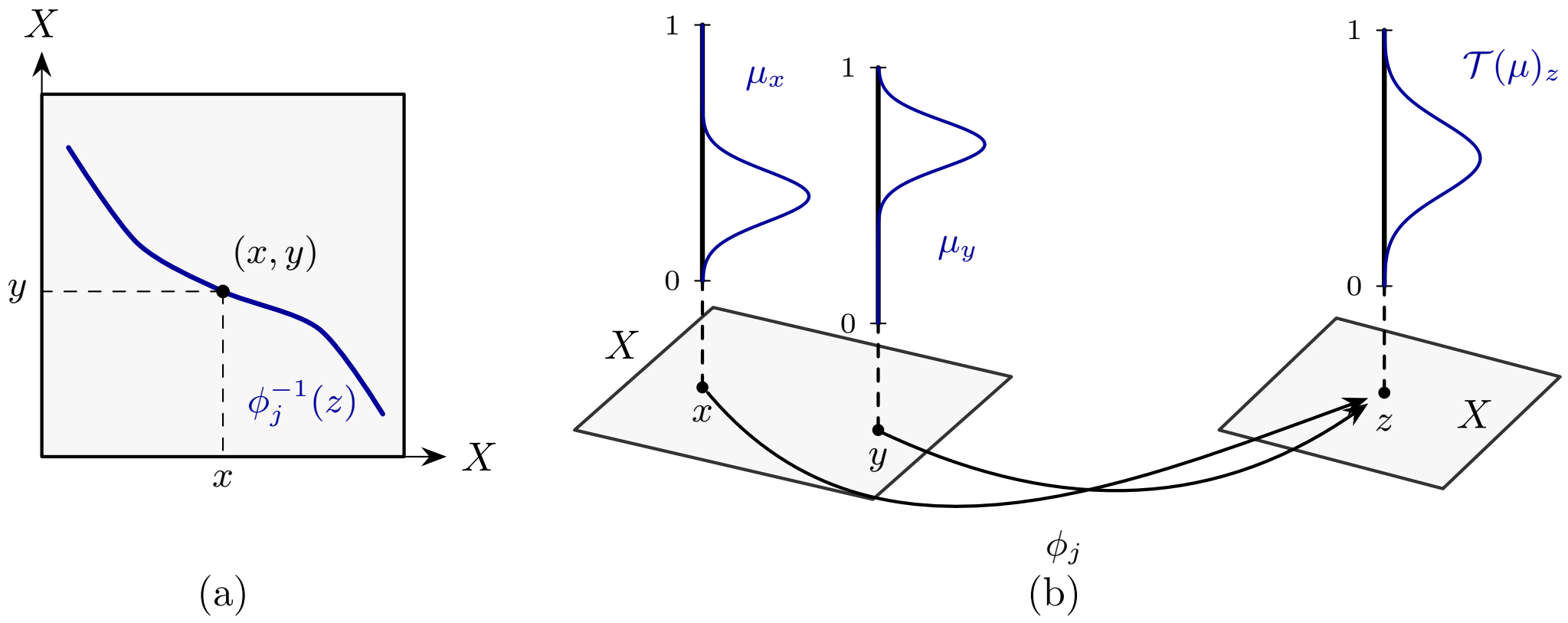
\begin{figure}[h!]
\centering
\begin{tikzpicture}[scale=0.92]
\begin{scope}
\draw[thick,fill=gray!6] (0,0) rectangle (3.4,3.4);
\draw[->] (0,0) -- (3.8,0) node[right] {$X$};
\draw[->] (0,0) -- (0,3.8) node[above] {$X$};
\draw[very thick,blue!60!black] plot[smooth] coordinates {(0.25,2.9) (0.9,2.0) (1.7,1.55) (2.6,1.2) (3.2,0.4)};
\node[blue!60!black,font=\small] at (2.45,0.5) {$\phi_j^{-1}(z)$};
\fill (1.7,1.55) circle (1.8pt);
\draw[dashed,thin] (1.7,1.55) -- (1.7,0) node[below,font=\small] {$x$};
\draw[dashed,thin] (1.7,1.55) -- (0,1.55) node[left,font=\small] {$y$};
\node[font=\small,above right] at (1.65,1.6) {$(x,y)$};
\node at (1.7,-1.3) {(a)};
\end{scope}
\begin{scope}[shift={(7.1,0.6)}]
\Xplanewide
\node at (-1.65,0.45) {$X$};
\fill (-0.9,0.05) circle (1.6pt) node[below=1pt,font=\small] {$x$};
\fill (0.75,-0.35) circle (1.6pt) node[below=1pt,font=\small] {$y$};
\begin{scope}[shift={(-0.9,0.05)}]\greyaxisat\densityat{0.33}{0.14}{1.0}{0}{0}\node[blue!60!black,font=\small] at (0.6,2.9) {$\mu_x$};\end{scope}
\begin{scope}[shift={(0.75,-0.35)}]\greyaxisat\densityat{0.7}{0.13}{1.0}{0}{0}\node[blue!60!black,font=\small] at (0.75,1.7) {$\mu_y$};\end{scope}
\end{scope}
\begin{scope}[shift={(12.6,0.6)}]
\Xplane
\fill (0,0) circle (1.6pt) node[below=2pt,font=\small] {$z$};
\node at (0.85,-0.2) {$X$};
\greyaxisat
\densityat{0.5}{0.2}{0.9}{0}{0}
\node[blue!60!black,font=\small] at (1.2,3.05) {$\T(\mu)_z$};
\end{scope}
\draw[->,thick] (6.25,0.6) to[out=-50,in=200] (12.45,0.55);
\draw[->,thick] (7.9,0.22) to[out=-25,in=215] (12.45,0.5);
\node[font=\small] at (9.6,-0.85) {$\phi_j$};
\node at (9.5,-1.3) {(b)};
\end{tikzpicture}
\caption{The transform for $m=2$. (a) The fibre $\phi_j^{-1}(z)\subseteq X^2$ consists of the pairs of parents $(x,y)$ of $z$, weighted by $\kappa_j(z,\cdot)$. (b) For each pair, the distributions $\mu_x$ and $\mu_y$ are combined into $(\rho_j)\pf(\mu_x\otimes \mu_y)$; $\T(\mu)_z$ is the average of these measures over the fibre and over $j$.}\label{fig:GIFS}
\end{figure}

A sample of $\T(\mu)_z$ is obtained as follows: choose $j$ with probability $p_j(z)$, choose the parents $x=(x_1,\dots,x_m)$ in the fibre $\phi_j^{-1}(z)$ according to $\kappa_j(z,\cdot)$, draw independent grey levels $S_1,\dots,S_m$ with laws $\mu_{x_1},\dots,\mu_{x_m}$, and return $\rho_j(S_1,\dots,S_m)$. See Figure~\ref{fig:GIFS}.

\subsection{The gain operator}

Let $\mu$ and $\nu$ be two images and let $D(x)=\dMK(\mu_x,\nu_x)$ be their distance at the pixel $x$. We want to estimate the distance between $\T(\mu)$ and $\T(\nu)$ at a pixel $z$. For the transform \eqref{eq:LTV} the pixel $z$ has a single parent for each $j$, and one obtains the bound $\sum_jp_j(z)\,a_j\,D(w_j^{-1}(z))$. When $z$ has many parents, the errors at all of them contribute, and by Lemmas~\ref{lem:mix} and~\ref{lem:product} the right bound is their average over the fibre, multiplied by the Lipschitz constants of the greyscale maps. This average depends linearly on the function $D$, and we give it a name.

For Borel $D:X\to[0,\infty]$ let
\begin{equation}\label{eq:R}
(\Rr D)(z)=\sum_{j\in\J}p_j(z)\int_{X^m}\sum_{i=1}^ma_{j,i}\,D(x_i)\,\kappa_j(z,dx).
\end{equation}

We call $\Rr$ the \emph{gain operator}: $(\Rr D)(z)$ is the error that the child $z$ inherits from its parents if the error at the pixel $x$ is $D(x)$. The purpose of introducing it is threefold. First, it shows that $\T$ is well defined on classes of images (Lemma~\ref{lem:welldef}). Second, after $k$ steps the error is bounded by $\Rr^kD$, so the convergence of the iterates of $\T$ follows from the decay of $\|\Rr^k\|$ (Theorem~\ref{thm:main}); this is more precise than estimating each step separately. Third, its norm can be computed exactly in terms of the densities $h_{j,i}$, and this is the source of the improvement of \eqref{eq:LTVcond} in Corollary~\ref{cor:LTV}. These properties are contained in the next two lemmas.

\begin{lemma}\label{lem:R}
\begin{enumerate}
\item[(a)] $\Rr D$ is Borel and $\int_X\Rr D\,d\lambda=\int_XD\,\eta\,d\lambda$.
\item[(b)] $\Rr$ defines a positive bounded linear operator on $L^1(\lambda)$, with $\|\Rr\|=\Lambda$.
\item[(c)] The adjoint of $\Rr$ on $L^\infty(\lambda)$ satisfies $\Rr^*1=\eta$ and $\|\Rr^k\|=\|(\Rr^*)^k1\|_\infty$. For $m=1$, writing $a_j=a_{j,1}$ and $h_j=h_{j,1}$,
\begin{equation}\label{eq:transfer}
(\Rr^*f)(x)=\sum_{j\in\J}a_j\,h_j(x)\,f(\phi_j(x)),
\end{equation}
where the series converges absolutely for a.e. $x$, since $\sum_ja_jh_j=\eta$.
\end{enumerate}
\end{lemma}
\begin{proof}
(a) Measurability is Lemma~\ref{lem:kernel}\,(a). By monotone convergence, \eqref{eq:kernel-int} with $\theta=p_j\lambda$, and \eqref{eq:change},
$$\int\Rr D\,d\lambda=\sum_{j,i}a_{j,i}\int_{X^m}D(x_i)\,\Pi_j(dx)=\sum_{j,i}a_{j,i}\int_XD\,h_{j,i}\,d\lambda=\int_XD\,\eta\,d\lambda .$$

(b) By (a), $\int\Rr|D|\,d\lambda\le\Lambda\|D\|_1$. Hence for $D\in L^1(\lambda)$ the integrals in \eqref{eq:R} converge absolutely for a.e. $z$, $\Rr D$ is linear in $D$, $|\Rr D|\le\Rr|D|$ and $\|\Rr D\|_1\le\Lambda\|D\|_1$; if $D=0$ a.e. then $\Rr|D|=0$ a.e., so $\Rr$ is well defined on classes. If $\Lambda>0$, $0<\varepsilon<\Lambda$ and $B=\{\eta>\Lambda-\varepsilon\}$, then $\lambda(B)>0$ and $D=\one_B/\lambda(B)$ satisfies $\|D\|_1=1$ and $\|\Rr D\|_1=\int D\eta\,d\lambda\ge\Lambda-\varepsilon$. Thus $\|\Rr\|=\Lambda$.

(c) By (a), $\int D\,\Rr^*1\,d\lambda=\int\Rr D\,d\lambda=\int D\eta\,d\lambda$ for all $D$, so $\Rr^*1=\eta$. The operator $(\Rr^*)^k$ is positive, hence $|(\Rr^*)^kf|\le\|f\|_\infty(\Rr^*)^k1$ and its norm is $\|(\Rr^*)^k1\|_\infty$; it equals the norm of $\Rr^k$. For $m=1$ and bounded $f\ge0$, $D\ge0$, by \eqref{eq:kernel-int} and \eqref{eq:zphi},
$$\int(\Rr D)f\,d\lambda=\sum_ja_j\int_X\int_XD(x)f(z)\,\kappa_j(z,dx)\,p_j(z)\,\lambda(dz)=\sum_ja_j\int_XD(x)f(\phi_j(x))\,\Pi_j(dx),$$
and $\Pi_j=h_j\lambda$, which gives \eqref{eq:transfer}.
\end{proof}

\begin{lemma}\label{lem:welldef}
For $\mu\in\Y$, formula \eqref{eq:T} defines $\T(\mu)_z\in\PG$ for $\lambda$-a.e. $z$, and $\T(\mu)\in\Y$ only depends on the class of $\mu$. Moreover, for $\mu,\nu\in\Y$ and $D(x)=\dMK(\mu_x,\nu_x)$,
\begin{equation}\label{eq:pointwise}
\dMK\big(\T(\mu)_z,\T(\nu)_z\big)\le(\Rr D)(z)\qquad\text{for }\lambda\text{-a.e. }z .
\end{equation}
\end{lemma}
\begin{proof}
Let $\Omega=\J\times X^m$ and, for $z$ in the full-measure Borel set $\{\sum_jp_j=1\}$, let $K(z,\{j\}\times E)=p_j(z)\,\kappa_j(z,E)$, a probability on $\Omega$ depending measurably on $z$. For Borel $\mu:X\to\PG$ put $\xi^\mu_{(j,x)}=(\rho_j)\pf(\mu_{x_1}\otimes\cdots\otimes \mu_{x_m})$. The map $(j,x)\mapsto\xi^\mu_{(j,x)}$ is Borel into $\PG$: $x\mapsto(\mu_{x_1},\dots,\mu_{x_m})$ is Borel into $\PG^m$, and $(\xi_1,\dots,\xi_m)\mapsto(\rho_j)\pf(\xi_1\otimes\cdots\otimes\xi_m)$ is Lipschitz by Lemma~\ref{lem:product}. Formula \eqref{eq:T} says that $\T(\mu)_z$ is the mixture $\int_\Omega\xi^\mu_\omega\,K(z,d\omega)$.

\emph{First moments.} Let $D_0(x)=\dMK(\mu_x,\delta_{t_0})$. Since $\delta_{\rho_j(t_0,\dots,t_0)}=(\rho_j)\pf(\delta_{t_0}\otimes\cdots\otimes\delta_{t_0})$, Lemma~\ref{lem:product} and \eqref{eq:dirac} give
$$\dMK(\xi^\mu_{(j,x)},\delta_{t_0})\le d_G(\rho_j(t_0,\dots,t_0),t_0)+\sum_ia_{j,i}D_0(x_i).$$
Integrating with respect to $K(z,\cdot)$, and then in $z$ with Lemma~\ref{lem:R}\,(a),
$$\int_X\int_\Omega\dMK(\xi^\mu_\omega,\delta_{t_0})\,K(z,d\omega)\,\lambda(dz)\le\sum_j\Big(\int p_j\,d\lambda\Big)d_G(\rho_j(t_0,\dots,t_0),t_0)+\Lambda\int D_0\,d\lambda<\infty .$$
Hence the inner integral is finite for $z$ outside a Borel null set. For such $z$, $\T(\mu)_z\in\PG$ by Lemma~\ref{lem:mix}, and $\dMK(\T(\mu)_z,\delta_{t_0})$ is at most the inner integral; elsewhere we put $\T(\mu)_z=\delta_{t_0}$. For Borel $A\subseteq G$, $z\mapsto\T(\mu)_z(A)=\int\xi^\mu_\omega(A)\,K(z,d\omega)$ is Borel by Lemma~\ref{lem:kernel}\,(a), so $z\mapsto\T(\mu)_z$ is Borel by Lemma~\ref{lem:meas}. Thus $\T(\mu)$ satisfies the conditions defining $\Y$.

\emph{Estimate.} By Lemmas~\ref{lem:mix} and~\ref{lem:product}, for a.e. $z$,
$$\dMK\big(\T(\mu)_z,\T(\nu)_z\big)\le\int_\Omega\dMK(\xi^\mu_\omega,\xi^\nu_\omega)\,K(z,d\omega)\le\sum_jp_j(z)\int_{X^m}\sum_ia_{j,i}D(x_i)\,\kappa_j(z,dx)=(\Rr D)(z).$$

\emph{Representatives.} If $\mu=\nu$ a.e., then $D=0$ a.e., so $\Rr D=0$ a.e. by Lemma~\ref{lem:R}, and $\T(\mu)=\T(\nu)$ a.e. by \eqref{eq:pointwise}.
\end{proof}

\subsection{Existence and uniqueness}

We can now state the main existence result. If the gain operator contracts, possibly only after several steps, then the images $\T^k(\mu)$ forget the initial image $\mu$ and converge to a unique fixed point. Part (iii) is the analogue of the collage theorem for IFS, which is the basis of the inverse problem in fractal image coding \cite{Barnsley,FV,KLMV}: if a given image $\mu$ is almost invariant under $\T$, then it is close to the fractal $\bar\mu$, which is determined by the system.

\begin{theorem}\label{thm:main}
Let $(\phi_j,p_j,\kappa_j,\rho_j)_{j\in\J}$ be a measure-valued system. Then $$\dY(\T^k(\mu),\T^k(\nu))\le\|\Rr^k\|\,\dY(\mu,\nu)\qquad\text{for all }\mu,\nu\in\Y\text{ and }k\ge1.$$ Suppose that
\begin{equation}\label{eq:H}
C:=\sum_{k=0}^\infty\|\Rr^k\|<\infty,
\end{equation}
which holds if and only if $\|\Rr^n\|<1$ for some $n\ge1$, that is, if and only if the spectral radius $r(\Rr)=\lim_k\|\Rr^k\|^{1/k}=\inf_k\|\Rr^k\|^{1/k}$ satisfies $r(\Rr)<1$. In particular \eqref{eq:H} holds if $\Lambda<1$, with $C\le\frac1{1-\Lambda}$. Then:
\begin{enumerate}
\item[(i)] there is a unique $\bar \mu\in\Y$ with $\T(\bar \mu)=\bar \mu$, the \emph{measure-valued fractal} of the system;
\item[(ii)] $\dY(\T^k(\mu),\bar \mu)\le\|\Rr^k\|\,\dY(\mu,\bar \mu)\to0$ for every $\mu\in\Y$;
\item[(iii)] (collage estimate) $\dY(\mu,\bar \mu)\le C\,\dY(\mu,\T(\mu))$ for every $\mu\in\Y$.
\end{enumerate}
\end{theorem}
\begin{proof}
Let $D_k(z)=\dMK(\T^k(\mu)_z,\T^k(\nu)_z)$. By \eqref{eq:pointwise} applied to $\T^{k-1}(\mu)$ and $\T^{k-1}(\nu)$, $D_k\le\Rr D_{k-1}$ a.e. Since $\Rr$ is positive, $D_k\le\Rr^kD_0$ a.e. by induction. Integrating, $\dY(\T^k\mu,\T^k\nu)=\|D_k\|_1\le\|\Rr^k\|\,\|D_0\|_1=\|\Rr^k\|\,\dY(\mu,\nu)$.

If \eqref{eq:H} holds then $\|\Rr^k\|\to0$, so $\|\Rr^n\|<1$ for some $n$. Conversely, writing $k=ln+r$ with $0\le r<n$, $\|\Rr^k\|\le\|\Rr^n\|^l\,\|\Rr\|^r$, and $\sum_k\|\Rr^k\|\le\big(\sum_{r<n}\Lambda^r\big)\big(1-\|\Rr^n\|\big)^{-1}<\infty$. If $\Lambda<1$ then $C\le\sum_k\Lambda^k$.

(i) Let $\mu\in\Y$. By the first part with $\nu=\T(\mu)$,
$$\sum_{k\ge0}\dY\big(\T^k(\mu),\T^{k+1}(\mu)\big)\le C\,\dY(\mu,\T(\mu))<\infty,$$
so $(\T^k(\mu))_k$ is a Cauchy sequence and converges to some $\bar \mu\in\Y$ by Theorem~\ref{thm:complete}. Since $\T$ is $\Lambda$-Lipschitz, $\T(\bar \mu)=\lim\T^{k+1}(\mu)=\bar \mu$. If $\bar \nu$ is another fixed point, then $\dY(\bar \mu,\bar \nu)=\dY(\T^k\bar \mu,\T^k\bar \nu)\le\|\Rr^k\|\,\dY(\bar \mu,\bar \nu)\to0$.

(ii) This is the first part with $\nu=\bar \mu$.

(iii) By the triangle inequality and the display above, $\dY(\mu,\T^n(\mu))\le\sum_{k<n}\dY(\T^k(\mu),\T^{k+1}(\mu))\le C\,\dY(\mu,\T(\mu))$. Let $n\to\infty$.
\end{proof}

\begin{remark}\label{rem:spectral}
By Lemma~\ref{lem:R}\,(c), $r(\Rr)$ is also the spectral radius of the adjoint $\Rr^*$ on $L^\infty(\lambda)$. For $m=1$ the operator $\Rr^*$ is the weighted transfer operator \eqref{eq:transfer}. The contractivity of the $\phi_j$ plays no role in Theorem~\ref{thm:main}.
\end{remark}

The next example shows that $r(\Rr)<1$ may hold when $\|\Rr\|>1$, and that the choice of the kernels matters.

\begin{example}[Two pixels]\label{ex:pixels}
Let $X=\{1,2\}$ with $\lambda(\{1\})=\lambda(\{2\})=\frac12$, $m=1$ and $G=\R$. For $j=1,2$ let $\phi_j$ be the constant map $\phi_j(x)=j$, let $p_j=\one_{\{j\}}$, and let $\rho_1(s)=\frac32s$ and $\rho_2(s)=\frac12s+1$. Both pixels are possible parents of the pixel $j$, and only the probability $\kappa_j(j,\cdot)$ matters.

(a) Let the parent of each pixel be the other pixel, i.e. $\kappa_1(1,\cdot)=\delta_2$ and $\kappa_2(2,\cdot)=\delta_1$. Then $h_1=\one_{\{2\}}$, $h_2=\one_{\{1\}}$ and
$$(\Rr D)(1)=\tfrac32D(2),\qquad(\Rr D)(2)=\tfrac12D(1).$$
Thus $\|\Rr\|=\Lambda=\frac32$, but $\Rr^2=\frac34\,\mathrm{Id}$, so $r(\Rr)=\frac{\sqrt3}2<1$. Theorem~\ref{thm:main} applies, although $\T$ itself is not a contraction. The fractal is the ordinary image with grey levels $6$ at the pixel $1$ and $4$ at the pixel $2$, since $\frac32\cdot4=6$ and $\frac12\cdot6+1=4$.

(b) Let the parent be chosen at random, i.e. $\kappa_j(j,\cdot)=\frac12(\delta_1+\delta_2)$; this is the canonical choice of Section~\ref{sec:selfsimilar}, with $q_1=q_2=\frac12$. Then $h_1=h_2=\frac12$ and $r(\Rr)=\Lambda=1$, and the mean grey level $M(\mu)=\int_X\int_\R t\,\mu_x(dt)\,\lambda(dx)$ satisfies
$$M(\T(\mu))=\tfrac12\cdot\tfrac32M(\mu)+\tfrac12\big(\tfrac12M(\mu)+1\big)=M(\mu)+\tfrac12 .$$
Hence $\T$ has no fixed point in $\Y$. In particular, the condition $r(\Rr)<1$ in Theorem~\ref{thm:main} cannot be replaced by $r(\Rr)\le1$.
\end{example}

\subsection{Degree one: injective maps and maps with countable fibres}

Before turning to the case of a continuum of preimages, we look at what the previous results say for ordinary iterated function systems. There are two points. For injective maps we recover the transform of La Torre and Vrscay, with a better constant. For non-injective maps with countable fibres we show that the transform has an equivalent representation with countably many injective branches, because by the Lusin--Novikov theorem such maps can be cut into injective pieces. This delimits the cases in which many preimages lead to a really different transform.

\begin{corollary}[Injective affine maps]\label{cor:LTV}
Let $X=G=[0,1]$, $\lambda$ the Lebesgue measure, $\J$ finite, and $w_j,\rho_j,p_j$ as in 1)--3) of the Introduction. The transform $M$ of \eqref{eq:LTV} satisfies
$$\dY(M\mu,M\nu)\le\Lambda\,\dY(\mu,\nu),\qquad\Lambda=\esssup_{x\in[0,1]}\sum_j|s_j|\,a_j\,p_j(w_j(x))\ \le\ \sum_j|s_j|\,a_j\sup_zp_j(z).$$
Hence $M$ has a unique fixed point as soon as $\Lambda<1$.
\end{corollary}
\begin{proof}
Let $\kappa_j(z,\cdot)=\delta_{w_j^{-1}(z)}$ for $z\in w_j(X)$ and $\kappa_j(z,\cdot)=\delta_0$ otherwise. This is a Markov kernel, because $w_j^{-1}$ is continuous on the closed interval $w_j(X)$, and \eqref{eq:T} is \eqref{eq:LTV}, since $p_j=0$ outside $w_j(X)$. For Borel $E\subseteq[0,1]$, the substitution $z=w_j(x)$ gives
$$\Pi_j(E)=\int_{w_j(X)}\one_E(w_j^{-1}(z))\,p_j(z)\,dz=\int_E|s_j|\,p_j(w_j(x))\,dx ,$$
so $h_j(x)=|s_j|\,p_j(w_j(x))$. Now apply Theorem~\ref{thm:main} with $\Lambda=\|\sum_ja_jh_j\|_\infty$.
\end{proof}

\begin{example}[The improvement is strict]\label{ex:strict}
Let $w_1(x)=\frac23x$, $w_2(x)=\frac23x+\frac13$ and $a_1=a_2=a$. The images overlap on $[\frac13,\frac23]$. Let $p_1=1$ on $[0,\frac13)$, $p_1=\frac12$ on $[\frac13,\frac23]$, $p_1=0$ on $(\frac23,1]$, and $p_2=1-p_1$. Then $h_1=\frac23$ on $[0,\frac12)$ and $h_1=\frac13$ on $(\frac12,1]$, while $h_2=\frac13$ on $[0,\frac12)$ and $h_2=\frac23$ on $(\frac12,1]$. Hence $h_1+h_2=1$ a.e. and $\Lambda=a$, whereas the left-hand side of \eqref{eq:LTVcond} is $\frac43a$. Condition \eqref{eq:LTVcond} requires $a<\frac34$; Corollary~\ref{cor:LTV} only requires $a<1$.
\end{example}

If $m=1$ and the fibres are countable, we do not leave the setting of injective maps, provided countably many of them are allowed.

\begin{proposition}\label{prop:branches}
Let $m=1$ and suppose that $\phi_j^{-1}(z)$ is countable for all $z\in X$, $j\in\J$. There are Borel partitions $X=\bigcup_lB_{j,l}$, finite or countable, such that $\phi_{j,l}:=\phi_j|_{B_{j,l}}$ is injective, and, with $p_{j,l}(z)=p_j(z)\,\kappa_j(z,B_{j,l})$,
$$\T(\mu)_z=\sum_{j,l}p_{j,l}(z)\,(\rho_j)\pf \mu_{\phi_{j,l}^{-1}(z)}\qquad\text{for }\lambda\text{-a.e. }z .$$
The number $\Lambda$ is the same for both representations.
\end{proposition}
\begin{proof}
Fix $j$ and omit it. The set $\Gamma=\{(z,x):\phi(x)=z\}$ is Borel with countable sections $\Gamma_z$. By the Lusin--Novikov theorem \cite[Theorem~18.10]{Kechris}, $\Gamma=\bigcup_l\Gamma_l$, where $\Gamma_l$ is the graph of a Borel map $f_l:E_l\to X$, $E_l\in\B(X)$. The set $B'_l=f_l(E_l)=\{x:\phi(x)\in E_l,\ f_l(\phi(x))=x\}$ is Borel, $\phi$ is injective on $B'_l$ with inverse $f_l$, and $\bigcup_lB'_l=X$. Let $B_l=B'_l\setminus\bigcup_{r<l}B'_r$. For $p\lambda$-a.e. $z$, $\kappa(z,\cdot)$ is concentrated on $\phi^{-1}(z)$, which meets $B_l$ in at most one point, namely $\phi_l^{-1}(z)$. Hence $\int\rho\pf \mu_x\,\kappa(z,dx)=\sum_l\kappa(z,B_l)\,\rho\pf \mu_{\phi_l^{-1}(z)}$, where the terms with $\kappa(z,B_l)=0$ are omitted. The genealogy measure of the $l$-th branch is the restriction of $\Pi$ to $B_l$, so its density is $h\,\one_{B_l}$, and $\sum_la\,h\,\one_{B_l}=a\,h$; thus $\eta$ and $\Lambda$ do not change.
\end{proof}

The bound in \eqref{eq:LTVcond}, in contrast, depends on the representation; see Example~\ref{ex:two}.

\section{Self-similar reference measures}\label{sec:selfsimilar}

In Section~\ref{sec:transform} the reference measure $\lambda$, the probabilities $p_j$ and the kernels $\kappa_j$ were arbitrary, and conditions (A1) and (A2) had to be assumed. We now describe a situation in which $p_j$ and $\kappa_j$ need not be chosen: they are determined by the maps $\phi_j$ and by a probability vector $(q_j)$, and conditions (A1) and (A2) hold automatically, with explicit densities $h_{j,i}$. This is the setting of Sections~\ref{sec:lift} and~\ref{sec:det}.

\subsection{Canonical kernels}

Consider the following random experiment. Draw $m$ parents independently according to $\lambda$, draw an index $j$ with probability $q_j$, and let $z=\phi_j(x_1,\dots,x_m)$ be the child. If the child has again the law $\lambda$, we say that $\lambda$ is self-similar. In this case the experiment itself tells how to go back from a child to its parents: we only have to compute the conditional law of $j$ and of $(x_1,\dots,x_m)$ given $z$. The conditional probabilities of the indices are the $p_j$, and the conditional laws of the parents are the kernels $\kappa_j$.

\begin{proposition}\label{prop:selfsimilar}
Let $\phi_j:X^m\to X$, $j\in\J$, be Borel, $q_j>0$ with $\sum_jq_j=1$, and suppose that $\lambda$ is \emph{self-similar}:
\begin{equation}\label{eq:selfsimilar}
\lambda=\sum_{j\in\J}q_j\,\sigma_j,\qquad\sigma_j=(\phi_j)\pf\lambda^{\otimes m}.
\end{equation}
Let $p_j=q_j\frac{d\sigma_j}{d\lambda}$ and let $\kappa_j$ be the disintegration of $\lambda^{\otimes m}$ along $\phi_j$. Then \textup{(A1)} and \textup{(A2)} hold, with
$$\Pi_j=q_j\,\lambda^{\otimes m},\qquad h_{j,i}=q_j,\qquad\Lambda=\sum_{j\in\J}q_j\sum_{i=1}^ma_{j,i}.$$
\end{proposition}
\begin{proof}
By \eqref{eq:selfsimilar}, $q_j\sigma_j\le\lambda$. Hence $\sigma_j\ll\lambda$ and $0\le p_j\le1$ $\lambda$-a.e.: if $p_j>1$ on a set $B$ with $\lambda(B)>0$, then $q_j\sigma_j(B)=\int_Bp_j\,d\lambda>\lambda(B)$. We choose versions with values in $[0,1]$. For Borel $B$, $\int_B\sum_jp_j\,d\lambda=\sum_jq_j\sigma_j(B)=\lambda(B)$, so $\sum_jp_j=1$ a.e.

Since $p_j\lambda=q_j\sigma_j$, property (i) of Theorem~\ref{thm:disint}, which holds $\sigma_j$-a.e., holds $p_j\lambda$-a.e., and by property (ii)
$$\Pi_j(E)=\int\kappa_j(z,E)\,p_j(z)\,\lambda(dz)=q_j\int\kappa_j(z,E)\,\sigma_j(dz)=q_j\,\lambda^{\otimes m}(E).$$
The marginals of $q_j\lambda^{\otimes m}$ are $q_j\lambda$. Hence $h_{j,i}=q_j$ and $\eta$ is the constant $\sum_{j,i}a_{j,i}q_j$.
\end{proof}

We call the resulting system $(\phi_j,p_j,\kappa_j,\rho_j)$ the \emph{canonical system} associated with $(\phi_j,q_j,\rho_j)_{j\in\J}$ and $\lambda$. Here $p_j(z)$ is the posterior probability that $z$ was produced by $\phi_j$, and $\kappa_j(z,\cdot)$ is the posterior law of its parents.

\begin{corollary}\label{cor:selfsimilar}
Let $\lambda$ be self-similar, let $\rho_j$ satisfy the Lipschitz condition in \textup{(A3)}, and suppose that $\sum_jq_j\,d_G(\rho_j(t_0,\dots,t_0),t_0)<\infty$ and $\sum_jq_j\sum_ia_{j,i}<1$. Then the canonical system has a unique measure-valued fractal $\bar \mu$, and Theorem~\ref{thm:main} applies with $\Lambda=\sum_jq_j\sum_ia_{j,i}$.
\end{corollary}
\begin{proof}
Combine Proposition~\ref{prop:selfsimilar} with Theorem~\ref{thm:main}; note that $\int p_j\,d\lambda=q_j$ in (A4).
\end{proof}

It remains to see that self-similar measures exist. This can be deduced from the theorem itself, applied to an image with a single pixel: such an image is just a probability on the greyscale space, and the fixed point equation becomes the equation of a Hutchinson measure.

\begin{corollary}[Hutchinson measures]\label{cor:onepixel}
Let $(E,d_E)$ be a complete separable metric space, $e_0\in E$, and let $\psi_j:E^m\to E$ satisfy $$d_E(\psi_j(s),\psi_j(s'))\le\sum_ir_{j,i}\,d_E(s_i,s'_i),\qquad s,s'\in E^m,$$ with $\sum_jq_j\sum_ir_{j,i}<1$ and $\sum_jq_j\,d_E(\psi_j(e_0,\dots,e_0),e_0)<\infty$. There is a unique $\zeta\in\Pp_1(E)$ with $\zeta=\sum_jq_j\,(\psi_j)\pf\zeta^{\otimes m}$.
\end{corollary}
\begin{proof}
Apply Corollary~\ref{cor:selfsimilar} with $X$ a single point, $\lambda$ its Dirac measure, $\phi_j$ the only map $X^m\to X$, $G=E$ and $\rho_j=\psi_j$. Then $\Y=\Pp_1(E)$ and $\T(\zeta)=\sum_jq_j(\psi_j)\pf\zeta^{\otimes m}$.
\end{proof}

For $m=1$ and finite $\J$ this goes back to Hutchinson \cite{Hutchinson}; for $m\ge2$ the Hutchinson measures of GIFS were studied in \cite{Mihail2009,MM2009}, and Strobin \cite{Strobin2020} proved existence and uniqueness for finite GIFS of generalized Matkowski contractions on complete metric spaces. For countable families of maps see \cite{Abraham}. Applied to $E=X$ and $\psi_j=\phi_j$, it provides self-similar reference measures $\lambda$.

\subsection{Contraction on average}

For a canonical system of degree one, the condition $\Lambda<1$ reads $\sum_jq_ja_j<1$. It involves the arithmetic mean of the Lipschitz constants, and it may fail because of a single strongly expanding greyscale map, even if this map is rarely used. However, the error after $k$ steps along a sequence of indices $j_1,\dots,j_k$ is multiplied by the product $a_{j_1}\cdots a_{j_k}$, and for independent indices the typical size of such a product is governed by the mean of the logarithms, that is, by the geometric mean. The next theorem shows that the weaker condition suggested by this remark is indeed sufficient. Since the results of Section~\ref{sec:transform} hold for an arbitrary greyscale space, it is enough to apply them with another metric on $G$.

\begin{theorem}\label{thm:average}
Let $(\phi_j,p_j,\kappa_j,\rho_j)_{j\in\J}$ be a measure-valued system with $\J$ finite. For $0<\varepsilon\le1$ let $\Y_\varepsilon$ be the space of images of the greyscale space $(G,d_G^\varepsilon)$.
\begin{enumerate}
\item[(a)] If $\Lambda_\varepsilon:=\big\|\sum_{j,i}a_{j,i}^\varepsilon\,h_{j,i}\big\|_\infty<1$ for some $\varepsilon\in(0,1]$, then $\T$ has a unique fixed point in $\Y_\varepsilon$, and Theorem~\ref{thm:main} holds in $\Y_\varepsilon$ with $\Lambda_\varepsilon$ in place of $\Lambda$.
\item[(b)] Let $m=1$, $a_j>0$ and $\sum_jh_j=1$ $\lambda$-a.e. If
$$\esssup_{x\in X}\ \sum_jh_j(x)\log a_j<0,$$
then $\Lambda_\varepsilon<1$ for all sufficiently small $\varepsilon>0$. In particular, for a canonical system of degree one it suffices that $\sum_jq_j\log a_j<0$.
\end{enumerate}
\end{theorem}
\begin{proof}
(a) For $0<\varepsilon\le1$, $d_G^\varepsilon$ is a metric with the same Cauchy sequences and the same topology as $d_G$, so $(G,d_G^\varepsilon)$ is complete and separable with the same Borel sets. By the subadditivity of $t\mapsto t^\varepsilon$,
$$d_G(\rho_j(s),\rho_j(s'))^\varepsilon\le\Big(\sum_ia_{j,i}\,d_G(s_i,s'_i)\Big)^\varepsilon\le\sum_ia_{j,i}^\varepsilon\,d_G(s_i,s'_i)^\varepsilon .$$
Hence the family is a measure-valued system for $(G,d_G^\varepsilon)$ with constants $a_{j,i}^\varepsilon$; (A1) and (A2) do not involve $G$, and (A4) holds since $\J$ is finite. Formula \eqref{eq:T} does not involve the metric, and Theorem~\ref{thm:main} applies.

(b) Let $L=\max_j|\log a_j|$ and let $-c<0$ be the essential supremum in the statement. From $e^y\le1+y+\frac{y^2}2e^{|y|}$ with $y=\varepsilon\log a_j$ and $\varepsilon\le1$ we get $a_j^\varepsilon\le1+\varepsilon\log a_j+\frac{\varepsilon^2}2L^2e^L$, so for a.e. $x$
$$\sum_ja_j^\varepsilon h_j(x)\le1-\varepsilon c+\tfrac{\varepsilon^2}2L^2e^L,$$
which is less than $1$, uniformly in $x$, for small $\varepsilon$. For a canonical system $h_j=q_j$ by Proposition~\ref{prop:selfsimilar}.
\end{proof}

Contraction on average is a classical assumption for random iterations of maps; see \cite{Elton}. For instance, if $G=\R$, $q_1=q_2=\frac12$, $\rho_1(s)=\frac s4$ and $\rho_2(s)=3s+1$, then $\sum_jq_ja_j=\frac{13}8>1$ but $\sum_jq_j\log a_j=\frac12\log\frac34<0$. For $m\ge2$ there is no logarithmic criterion of this type: if at least two of the constants $a_{j,i}$ are positive for each $j$, then $\sum_jq_j\sum_ia_{j,i}^\varepsilon\to\sum_jq_j\,\#\{i:a_{j,i}>0\}\ge2$ as $\varepsilon\to0$.

\begin{remark}[First moments]\label{rem:moments}
The fixed point of Theorem~\ref{thm:average} belongs to $\Y_\varepsilon$, which contains $\Y$ because $t^\varepsilon\le1+t$. If $\Lambda<1$ then it belongs to $\Y$, by uniqueness, but in general its first moments may be infinite. For instance, let $\rho_1(s)=\frac s4$, $\rho_2(s)=3s+1$ and $q_1=q_2=\frac12$, as above. Both maps preserve $[0,\infty)$, so the iterates of the image $\delta_0$, and hence $\bar\mu$, are concentrated on $[0,\infty)$. Integrating the fixed point equation, we see that $M=\int_X\int_\R t\,\bar\mu_x(dt)\,\lambda(dx)\in[0,\infty]$ satisfies
$$M=\tfrac12\cdot\tfrac M4+\tfrac12(3M+1)=\tfrac{13}8M+\tfrac12 .$$
Hence $M=\infty$ and $\bar\mu\notin\Y$.
\end{remark}

\section{Lifting to $X\times G$}\label{sec:lift}

A measure-valued image can be regarded in two ways: as a map $x\mapsto\mu_x$, or as a single measure on $X\times G$ whose conditional measures on the vertical fibres $\{x\}\times G$ are the $\mu_x$. In this section we translate the transform into the second language. The purpose is twofold. On the one hand, for self-similar $\lambda$ the transform becomes the usual Markov operator of a product system, which connects the measure-valued fractal with the theory of Hutchinson measures and gives information on $\bar\mu$, such as the law of the grey level of a random pixel. On the other hand, the translation makes clear what is lost when the image is replaced by the measure on $X\times G$ (Remark~\ref{rem:beyond}).

For $\mu\in\Y$ let $\lift \mu$ be the probability on $X\times G$ given by
\begin{equation}\label{eq:lift}
\int F\,d\lift \mu=\int_X\int_GF(x,t)\,\mu_x(dt)\,\lambda(dx),\qquad F\ge0\text{ Borel}.
\end{equation}
Its first marginal is $\lambda$, its conditional measures are the $\mu_x$, and $\int d_G(t,t_0)\,d\lift \mu=\int\dMK(\mu_x,\delta_{t_0})\,\lambda(dx)<\infty$. Conversely, by Theorem~\ref{thm:disint} applied to the projection $X\times G\to X$, every probability $\Theta$ on $X\times G$ with first marginal $\lambda$ and $\int d_G(t,t_0)\,d\Theta<\infty$ is $\lift \mu$ for a unique $\mu\in\Y$. Put
$$\Phi_j:(X\times G)^m\to X\times G,\qquad\Phi_j\big((x_1,s_1),\dots,(x_m,s_m)\big)=\big(\phi_j(x_1,\dots,x_m),\,\rho_j(s_1,\dots,s_m)\big).$$

\begin{theorem}\label{thm:lift}
\begin{enumerate}
\item[(a)] For every measure-valued system, $\mu\in\Y$ and Borel $F:X\times G\to[0,\infty]$,
$$\int F\,d\lift{\T(\mu)}=\sum_{j\in\J}\int_{X^m}\int_{G^m}F\big(\phi_j(x),\rho_j(s)\big)\,\mu_{x_1}(ds_1)\cdots \mu_{x_m}(ds_m)\,\Pi_j(dx).$$
For $m=1$ this reads $\lift{\T(\mu)}=\sum_j(\Phi_j)\pf(h_j\,\lift \mu)$, where $h_j$ is regarded as a function on $X\times G$.
\item[(b)] For a canonical system,
$$\lift{\T(\mu)}=\sum_{j\in\J}q_j\,(\Phi_j)\pf\,\lift \mu^{\,\otimes m}.$$
Hence $\mu$ is a fixed point of $\T$ if and only if $\lift \mu$ is a Hutchinson measure of the product system $(\Phi_j,q_j)_{j\in\J}$.
\item[(c)] Suppose, in the canonical case, that $\T$ has a unique fixed point $\bar \mu$, and let $\mathcal{C}\subseteq\Pp(X)$ be a set of probabilities in which $\lambda$ is the only self-similar measure. (For instance, if $X$ and the $\phi_j$ satisfy the assumptions of Corollary~\ref{cor:onepixel} and $\lambda\in\Pp_1(X)$, one can take $\mathcal{C}=\Pp_1(X)$, which is equal to $\Pp(X)$ if $X$ is bounded.) Then $\lift{\bar \mu}$ is the only Hutchinson measure $\Theta$ of $(\Phi_j,q_j)_{j\in\J}$ with first marginal in $\mathcal{C}$ and $\int d_G(t,t_0)\,d\Theta<\infty$. Moreover, $\zeta:=\int_X\bar \mu_x\,\lambda(dx)$ is a Hutchinson measure of the greyscale system: $\zeta=\sum_jq_j(\rho_j)\pf\zeta^{\otimes m}$.
\end{enumerate}
\end{theorem}
\begin{proof}
(a) By \eqref{eq:T} and \eqref{eq:change}, for a.e. $z$,
$$\int_GF(z,t)\,\T(\mu)_z(dt)=\sum_jp_j(z)\int_{X^m}\int_{G^m}F(z,\rho_j(s))\,\mu_{x_1}(ds_1)\cdots \mu_{x_m}(ds_m)\,\kappa_j(z,dx).$$
By \eqref{eq:zphi} we may replace $z$ by $\phi_j(x)$ inside the integral with respect to $\kappa_j(z,\cdot)$, for $p_j\lambda$-a.e. $z$. The inner integral is then a Borel function of $x$ alone; we integrate in $z$ and use \eqref{eq:kernel-int} with $\theta=p_j\lambda$. For $m=1$, $\Pi_j=h_j\lambda$ and the right-hand side is $\sum_j\int F(\Phi_j(x,s))\,h_j(x)\,\lift \mu(dx,ds)$.

(b) Here $\Pi_j=q_j\lambda^{\otimes m}$ by Proposition~\ref{prop:selfsimilar}, and by Fubini's theorem $\lambda(dx_1)\mu_{x_1}(ds_1)\cdots\lambda(dx_m)\mu_{x_m}(ds_m)$ is the measure $\lift \mu^{\,\otimes m}$. The last statement follows because $\mu\mapsto\lift \mu$ is injective.

(c) Let $\Theta=\sum_jq_j(\Phi_j)\pf\Theta^{\otimes m}$ be as in the statement. Projecting to $X$, its first marginal $\theta$ satisfies $\theta=\sum_jq_j(\phi_j)\pf\theta^{\otimes m}$, so $\theta=\lambda$. Hence $\Theta=\lift \mu$ for some $\mu\in\Y$, and $\mu=\bar \mu$ by (b) and uniqueness. The measure $\zeta$ is the second marginal of $\lift{\bar \mu}$, and projecting the equation of (b) to $G$ gives the equation for $\zeta$.
\end{proof}

\begin{remark}[What the transform adds to the lifting]\label{rem:beyond}
If $\lambda$ is self-similar and the $\phi_j$ and $\rho_j$ are contractions, the $\Phi_j$ are contractions of $X\times G$, and the existence of $\bar \mu$ can be obtained by disintegrating their Hutchinson measure. The approach of Section~\ref{sec:transform} gives more in three respects.

(1) The $\phi_j$ are only Borel, and the reference measure and the weights $p_j$ are arbitrary. In (a) with $m=1$ the weights $h_j$ need not add up to one, so that $(\Phi_j,h_j)$ is not a system with place-dependent probabilities.

(2) Convergence in $\dY$ is stronger than convergence of the lifted measures. Let $d_X$ be a bounded metric which induces the topology of $X$. With the metric $d_X+d_G$ on $X\times G$ we have $\dMK(\lift \mu,\lift \nu)\le\dY(\mu,\nu)$: for a $1$-Lipschitz $F$, $\int F\,d\lift \mu-\int F\,d\lift \nu\le\int_X\dMK(\mu_x,\nu_x)\,\lambda(dx)$, because each $F(x,\cdot)$ is $1$-Lipschitz. There is no converse. Let $X=[0,1]$, $\lambda$ the Lebesgue measure, $G=\{0,1\}$ and $\mu^n_x=\delta_{r_n(x)}$, where $r_n(x)$ is the $n$-th binary digit of $x$. Then $\lift{\mu^n}\to\lambda\otimes\frac12(\delta_0+\delta_1)$ weakly, because for a dyadic interval $I$ of length $2^{-l}$ and $f:G\to\R$ we have $\int\one_I(x)f(t)\,d\lift{\mu^n}=\lambda(I)\,\frac{f(0)+f(1)}2$ as soon as $n>l$; but $\dY(\mu^n,\mu^k)=\lambda(\{r_n\ne r_k\})=\frac12$ for $n\ne k$. Thus $\dY$-convergence of the iterates gives convergence of the images pixel by pixel, in mean, which is not visible at the level of $X\times G$.

(3) The collage estimate of Theorem~\ref{thm:main}\,(iii) is expressed in terms of images.
\end{remark}

\section{Deterministic and random fractals}\label{sec:det}

The measure-valued fractal is obtained by a random procedure: the index $j$, the parents and their grey levels are drawn at random. It may nevertheless happen that the result is not random at all, i.e. that the grey level of almost every pixel is determined by the pixel. In this section we study when this occurs. We first characterize it by a functional equation, then we show by an example that a second preimage may be enough to create randomness, and finally we prove that the two behaviours, deterministic and random, cannot coexist in the same fractal, under natural assumptions on the system.

We fix the terminology. Let $\Dd=\{\delta_t:t\in G\}\subseteq\PG$. By \eqref{eq:dirac}, $t\mapsto\delta_t$ is an isometry of the complete space $G$ onto $\Dd$, so $\Dd$ is closed in $\PG$. In particular $\{x:\mu_x\in\Dd\}$ is a Borel set for every image $\mu$. We say that $\mu\in\Y$ is \emph{deterministic} if $\mu_x\in\Dd$ for a.e. $x$, i.e. if $\mu_x=\delta_{g(x)}$ a.e. for a Borel map $g:X\to G$.

\subsection{Deterministic fractals are homomorphisms}

If $\mu$ is an ordinary image, $\mu_x=\delta_{g(x)}$, then the only possible grey level produced by the parents $x_1,\dots,x_m$ is $\rho_j(g(x_1),\dots,g(x_m))$. In general different parents of the same child $z$ produce different grey levels, and $\T(\mu)_z$ is no longer a Dirac measure. For the image to be invariant, all the parents of $z$ must agree, and the common value must be $g(z)$. The next theorem makes this precise.

\begin{theorem}\label{thm:det}
Let $(\phi_j,p_j,\kappa_j,\rho_j)_{j\in\J}$ be a measure-valued system and let $g:X\to G$ be Borel with $\int d_G(g(x),t_0)\,\lambda(dx)<\infty$. The image $x\mapsto\delta_{g(x)}$ is a fixed point of $\T$ if and only if, for every $j\in\J$,
\begin{equation}\label{eq:hom}
g\big(\phi_j(x_1,\dots,x_m)\big)=\rho_j\big(g(x_1),\dots,g(x_m)\big)\qquad\text{for }\Pi_j\text{-a.e. }(x_1,\dots,x_m)\in X^m .
\end{equation}
For a canonical system, ``$\Pi_j$-a.e.'' is ``$\lambda^{\otimes m}$-a.e.''. Consequently, if $\T$ has a unique fixed point $\bar \mu$, then $\bar \mu$ is deterministic if and only if \eqref{eq:hom} has a solution $g$ with $\int d_G(g,t_0)\,d\lambda<\infty$, and then $\bar \mu_x=\delta_{g(x)}$.
\end{theorem}
\begin{proof}
Write $\rho_j(g(x))=\rho_j(g(x_1),\dots,g(x_m))$. Since $(\rho_j)\pf(\delta_{g(x_1)}\otimes\cdots\otimes\delta_{g(x_m)})=\delta_{\rho_j(g(x))}$, the transform of the image $x\mapsto\delta_{g(x)}$ at $z$ is the measure $\sum_jp_j(z)\int\delta_{\rho_j(g(x))}\,\kappa_j(z,dx)$. It equals $\delta_{g(z)}$ if and only if it gives mass zero to $G\setminus\{g(z)\}$, i.e.
$$N(z):=\sum_jp_j(z)\,\kappa_j\big(z,\{x:\rho_j(g(x))\ne g(z)\}\big)=0 .$$
By \eqref{eq:zphi}, for $p_j\lambda$-a.e. $z$ we may replace $g(z)$ by $g(\phi_j(x))$ here. Integrating with respect to $\lambda$,
$$\int_XN\,d\lambda=\sum_j\Pi_j\big(\{x:\rho_j(g(x))\ne g(\phi_j(x))\}\big).$$
Since $N\ge0$, $N=0$ a.e. if and only if every term on the right-hand side vanishes, which is \eqref{eq:hom}. In the canonical case $\Pi_j=q_j\lambda^{\otimes m}$ with $q_j>0$.
\end{proof}

Equation \eqref{eq:hom} says that $g$ is, almost everywhere, a homomorphism from $X$ with the $m$-ary operations $\phi_j$ to $G$ with the operations $\rho_j$. For $m=1$ it is the semiconjugacy equation $g\circ\phi_j=\rho_j\circ g$. If $X=G$ and $\phi_j=\rho_j$, then $g(x)=x$ is a solution and $\bar \mu_x=\delta_x$.

\begin{corollary}\label{cor:oneparent}
Suppose that \eqref{eq:H} holds and that for $\lambda$-a.e. $z$ we have $p_j(z)\in\{0,1\}$ for all $j$, and $\kappa_j(z,\cdot)$ is a Dirac measure when $p_j(z)=1$. Then $\bar \mu$ is deterministic.
\end{corollary}
\begin{proof}
If $\mu$ is deterministic, so is $\T(\mu)$: for a.e. $z$ there is a single $j$ with $p_j(z)=1$ and a single $m$-tuple $x$ of parents, whose components avoid the exceptional null set of $\mu$ by the absolute continuity in (A2), so that $\T(\mu)_z=\delta_{\rho_j(g(x))}$. The set of deterministic images is closed in $\Y$, because a convergent sequence in $\Y$ has a subsequence converging in $\PG$ for a.e. $x$ and $\Dd$ is closed. It is nonempty, since it contains the constant image $\delta_{t_0}$, and $\bar \mu$ is the limit of the iterates of any of its elements by Theorem~\ref{thm:main}\,(ii).
\end{proof}

Thus, for injective maps, randomness can only be created by overlaps, i.e. by the values $0<p_j<1$, as in the examples of \cite{MR2671942}. The next example shows that a second preimage is enough to create it without overlaps.

\begin{figure}[h!]
\centering
\begin{tikzpicture}[scale=3.1]
\begin{scope}
\draw[thick,fill=gray!6] (0,0) rectangle (1,1);
\draw[very thick,blue!60!black] (0,0) -- (1,1);
\node[below] at (0.5,-0.05) {$x$}; \node[left] at (-0.03,0.5) {$t$};
\foreach \v/\l in {0/0,1/1} {\node[below,font=\scriptsize] at (\v,0) {$\l$};}
\node[left,font=\scriptsize] at (0,1) {$1$};
\node[blue!60!black,font=\small,anchor=west] at (0.06,0.85) {$\bar \mu_x=\delta_x$};
\node at (0.5,-0.32) {(a)};
\end{scope}
\begin{scope}[shift={(1.75,0)}]
\draw[thick,fill=gray!6] (0,0) rectangle (1,1);
\fill[blue!28] (0,0) rectangle (0.5,0.5);
\fill[blue!28] (0.5,0.5) rectangle (1,1);
\draw[blue!60!black] (0,0) rectangle (0.5,0.5) (0.5,0.5) rectangle (1,1);
\draw[thick] (0,0) rectangle (1,1);
\node[below] at (0.5,-0.05) {$x$}; \node[left] at (-0.03,0.5) {$t$};
\foreach \v/\l in {0/0,1/1} {\node[below,font=\scriptsize] at (\v,0) {$\l$};}
\node[left,font=\scriptsize] at (0,1) {$1$};
\node[blue!60!black,font=\small] at (0.25,0.25) {$U_1$};
\node[blue!60!black,font=\small] at (0.75,0.75) {$U_2$};
\node at (0.5,-0.32) {(b)};
\end{scope}
\end{tikzpicture}
\caption{The fractals of Example~\ref{ex:two}, as subsets of $X\times G$. (a) One preimage: the ordinary image $g(x)=x$. (b) Two preimages, with the same intervals and the same greyscale maps: $\bar \mu_x$ is uniform on the vertical section of the shaded squares.}\label{fig:two}
\end{figure}
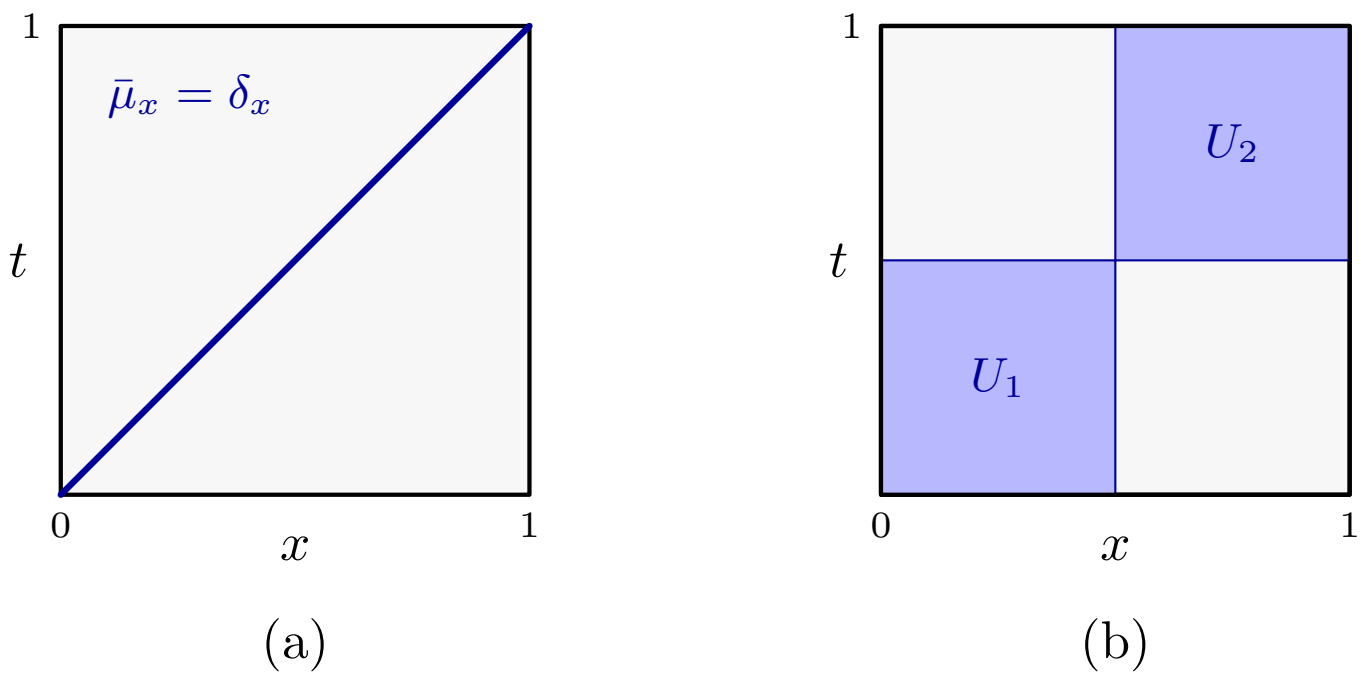

\begin{example}[One and two preimages]\label{ex:two}
Let $X=[0,1)$ with the Lebesgue measure $\lambda$, $G=[0,1]$, $q_1=q_2=\frac12$, $I_1=[0,\frac12)$, $I_2=[\frac12,1)$ and $\rho_j(s)=\frac{s+j-1}2$. Consider
$$w_j(x)=\frac{x+j-1}2\qquad\text{and}\qquad\phi_j(x)=\frac{\theta(x)+j-1}2,\quad\theta(x)=2x\ (\mathrm{mod}\ 1).$$
Since $\theta\pf\lambda=\lambda$, $\lambda$ is self-similar for both families, with the same $\sigma_j=2\lambda|_{I_j}$ and $p_j=\one_{I_j}$. There are no overlaps, and $\Lambda=\frac12$ in both cases.

(a) For $(w_j)$ each $z$ has one preimage, and $g(x)=x$ solves \eqref{eq:hom}, since $w_j$ is the restriction of $\rho_j$ to $X$. Hence $\bar \mu_x=\delta_x$.

(b) For $(\phi_j)$ each $z\in I_j$ has the two preimages $\frac y2$ and $\frac{y+1}2$, $y=2z-j+1$. The canonical kernel gives them mass $\frac12$ each: for bounded Borel $F$,
$$\int_{I_j}\frac{F(\frac y2)+F(\frac{y+1}2)}2\,\sigma_j(dz)=\int_0^1\frac{F(\frac y2)+F(\frac{y+1}2)}2\,dy=\int_0^{1/2}F\,d\lambda+\int_{1/2}^1F\,d\lambda=\int F\,d\lambda .$$
We claim that $\bar \mu_z$ is the uniform distribution $U_j$ on $I_j$ for $z\in I_j$. Indeed, let $\mu_z=U_j$ for $z\in I_j$. One of the preimages of $z$ lies in $I_1$ and the other in $I_2$, so
$$\T(\mu)_z=(\rho_j)\pf\big(\tfrac12U_1+\tfrac12U_2\big)=(\rho_j)\pf\lambda=U_j=\mu_z,\qquad z\in I_j,$$
and the fixed point is unique. See Figure~\ref{fig:two}.

By Proposition~\ref{prop:branches}, (b) can be written with four injective branches, each of slope $1$, with $a_{j,l}=\frac12$ and $p_{j,l}=\frac12\one_{I_j}$. These branches are only defined on subintervals of $X$, so this is not literally the setting of \eqref{eq:LTV}; but if we apply \eqref{eq:LTVcond} formally to them, its left-hand side equals $4\cdot1\cdot\frac12\cdot\frac12=1$ and the condition fails, although $\Lambda=\frac12$.
\end{example}

\subsection{A zero--one law}

By definition a fractal is deterministic when $\bar\mu_x$ is a Dirac measure for almost every $x$. A priori there is an intermediate possibility: $\bar\mu_x$ could be a Dirac measure on a set of pixels of positive measure and a non-degenerate one on another set of positive measure. The zero--one law excludes this, for all $m\ge2$ and, under an ergodicity assumption, for $m=1$. The idea is simple. If the grey level of a child is not random, then the grey levels of all its parents cannot be random either, provided that the greyscale maps are injective in each variable. Hence the set of pixels with deterministic grey level is inherited by the parents. For $m\ge2$ a child has several independent parents, all of which must belong to this set, and this is only possible if the measure $c$ of the set satisfies $c\le c^m$.

We shall need the notion of ergodicity only for $m=1$.

Let $(\phi_j,p_j,\kappa_j,\rho_j)_{j\in\J}$ be a canonical system. For $m=1$ we say that $\lambda$ is \emph{ergodic} if every Borel $B\subseteq X$ such that $\one_B\circ\phi_j=\one_B$ $\lambda$-a.e. for all $j$ satisfies $\lambda(B)\in\{0,1\}$. This holds if $\lambda$ is the only self-similar probability which is absolutely continuous with respect to $\lambda$ (e.g. under the assumptions of Corollary~\ref{cor:onepixel} with $E=X$ bounded and $\psi_j=\phi_j$). Indeed, if $B$ is invariant and $\lambda(B)>0$, then for every Borel $E$
$$\sum_jq_j\,\lambda\big(B\cap\phi_j^{-1}(E)\big)=\sum_jq_j\,\lambda\big(\phi_j^{-1}(B\cap E)\big)=\lambda(B\cap E),$$
so $\lambda(B)^{-1}\lambda|_B$ is self-similar, hence equal to $\lambda$, and $\lambda(B)=1$.

\begin{theorem}[Zero--one law]\label{thm:zeroone}
Let $\bar \mu\in\Y$ be a fixed point of the transform of a canonical system, and suppose that every $\rho_j:G^m\to G$ is injective in each variable when the others are fixed. Let $X_\Dd=\{x\in X:\bar \mu_x\in\Dd\}$, which is a Borel set because $\Dd$ is closed.
\begin{enumerate}
\item[(a)] If $m\ge2$, then $\lambda(X_\Dd)\in\{0,1\}$.
\item[(b)] If $m=1$, then $\one_{X_\Dd}\circ\phi_j=\one_{X_\Dd}$ $\lambda$-a.e. for all $j$. If $\lambda$ is ergodic, then $\lambda(X_\Dd)\in\{0,1\}$.
\end{enumerate}
Hence, if $m\ge2$, or if $m=1$ and $\lambda$ is ergodic, exactly one of the following holds: either $\bar \mu$ is deterministic, $\bar \mu_x=\delta_{g(x)}$ with $g$ a solution of \eqref{eq:hom}; or $\bar \mu_x$ is not a Dirac measure for $\lambda$-a.e. $x$.
\end{theorem}
\begin{proof}
\emph{Step 1.} \emph{If $\xi_1,\dots,\xi_m\in\PG$ and $(\rho_j)\pf(\xi_1\otimes\cdots\otimes\xi_m)$ is a Dirac measure $\delta_t$, then every $\xi_i$ is a Dirac measure.} We have $\rho_j(s)=t$ for $\xi_1\otimes\cdots\otimes\xi_m$-a.e. $s$. By Fubini's theorem there is a choice of the variables $s_l$, $l\ne i$, such that $\rho_j(s_1,\dots,s_m)=t$ for $\xi_i$-a.e. $s_i$. Since $\rho_j$ is injective in $s_i$, there is only one such $s_i$, and $\xi_i$ is concentrated at it.

\emph{Step 2.} \emph{If a mixture $\int\xi_\omega\,\theta(d\omega)$ is a Dirac measure $\delta_t$, then $\xi_\omega=\delta_t$ for $\theta$-a.e. $\omega$}, because $\int\xi_\omega(G\setminus\{t\})\,\theta(d\omega)=0$.

\emph{Step 3: the parents of a pixel of $X_\Dd$ belong to $X_\Dd$.} By the fixed point equation, for a.e. $z\in X_\Dd$ the mixture $\T(\bar \mu)_z$ is a Dirac measure. By Steps 1 and 2, for every $j$ with $p_j(z)>0$ and for $\kappa_j(z,\cdot)$-a.e. $x$ we have $x_1,\dots,x_m\in X_\Dd$. Therefore
$$\sum_jp_j(z)\,\one_{X_\Dd}(z)\,\kappa_j(z,X^m\setminus X_\Dd^m)=0\qquad\text{for a.e. }z .$$
We integrate in $z$. Using \eqref{eq:zphi} and $\Pi_j=q_j\lambda^{\otimes m}$,
$$\sum_jq_j\,\lambda^{\otimes m}\big(\phi_j^{-1}(X_\Dd)\setminus X_\Dd^m\big)=0,$$
that is, for every $j$,
\begin{equation}\label{eq:backward}
\phi_j^{-1}(X_\Dd)\subseteq X_\Dd^m\qquad\text{up to a }\lambda^{\otimes m}\text{-null set}.
\end{equation}

\emph{Step 4: conclusion.} By \eqref{eq:selfsimilar} and \eqref{eq:backward},
\begin{equation}\label{eq:power}
\lambda(X_\Dd)=\sum_jq_j\,\lambda^{\otimes m}\big(\phi_j^{-1}(X_\Dd)\big)\le\sum_jq_j\,\lambda(X_\Dd)^m=\lambda(X_\Dd)^m .
\end{equation}
If $m\ge2$, a number $c\in[0,1]$ with $c\le c^m$ is $0$ or $1$, which proves (a). If $m=1$, \eqref{eq:power} is an equality, so $\lambda(\phi_j^{-1}(X_\Dd))=\lambda(X_\Dd)$ for every $j$, since $q_j>0$ and each term is at most $\lambda(X_\Dd)$. Together with \eqref{eq:backward} this gives $\phi_j^{-1}(X_\Dd)=X_\Dd$ up to a null set, which is (b). The last statement follows from Theorem~\ref{thm:det}.
\end{proof}

\begin{remark}\label{rem:known}
The idea of the proof is, to some extent, known in the literature, although in a different context. A property of rooted trees is called inherited if it holds for all finite trees and passes from a tree to the descendant trees of the children of its root, and every inherited property of a Galton--Watson tree has conditional probability $0$ or $1$ given nonextinction \cite[Proposition~5.6]{LP}. In Theorem~\ref{thm:zeroone} the inherited property is that of having a Dirac measure as value, and it passes from a pixel to its parents. The difference is that here we condition only on the pixel, and not on the whole tree of its ancestors, which remains random; this is why the values may be non-degenerate even if there are no overlaps.
\end{remark}

\begin{remark}\label{rem:ergodic}
(1) For $m=1$ ergodicity cannot be omitted. On $X=[0,2)$, with $\lambda$ one half of the Lebesgue measure, let $\phi_1,\phi_2$ act on $[0,1)$ as the maps $w_1,w_2$ of Example~\ref{ex:two}\,(a), and on $[1,2)$ as a translated copy of the maps of Example~\ref{ex:two}\,(b), with the same $\rho_j$. Then $\lambda$ is self-similar and $\lambda(X_\Dd)=\frac12$. By (a), nothing of this kind can happen for a GIFS of degree $m\ge2$.

(2) The proof uses only two properties of the class $\Dd$: it is Borel, and it is inherited by the factors of $(\rho_j)\pf(\xi_1\otimes\cdots\otimes\xi_m)$ and by almost all the components of a mixture. The same argument applies, for each $n\ge1$, to the closed class of measures supported on at most $n$ points.
\end{remark}

\subsection{A GIFS with contractive maps}

We illustrate the results with a GIFS of degree two on the interval, in which all the maps are contractions, the maps $\phi_j$ have no overlaps, and the fibres are segments. As there are no overlaps, the index $j$ is determined by the pixel, and any randomness in $\bar\mu$ is due to the continuum of parents of each pixel. The kernels can be computed explicitly, and the zero--one law reduces the proof that $\bar\mu_x$ is random for almost every $x$ to showing that a functional equation has no solution.

\begin{figure}[t]
\centering
\begin{tikzpicture}[scale=3.2]
\draw[thick,fill=gray!6] (0,0) rectangle (1,1);
\foreach \t in {0.25,0.5,0.75,1.5,1.75} {
  \draw[gray,thin] ({max(0,\t-1)},{\t-max(0,\t-1)}) -- ({min(1,\t)},{\t-min(1,\t)});}
\draw[very thick,blue!60!black] (0.15,1) -- (1,0.15);
\node[blue!60!black,font=\small,above right] at (0.6,0.55) {$\Sigma_{\tau}$};
\node[below,font=\small] at (0,0) {$0$}; \node[below,font=\small] at (1,0) {$1$};
\node[left,font=\small] at (0,1) {$1$};
\node[below] at (0.5,-0.06) {$x$}; \node[left] at (-0.05,0.5) {$y$};
\draw[very thick] (2.0,0) -- (2.0,1);
\foreach \k in {0,1,2,3} \draw (1.96,\k/3) -- (2.04,\k/3);
\node[right,font=\small] at (2.05,0) {$0$};
\node[right,font=\small] at (2.05,1/3) {$\tfrac13$};
\node[right,font=\small] at (2.05,2/3) {$\tfrac23$};
\node[right,font=\small] at (2.05,1) {$1$};
\fill[blue!60!black] (2.0,0.555) circle (0.55pt) node[right=1pt,font=\small] {$z$};
\draw[decorate,decoration={brace,amplitude=3pt,mirror}] (2.25,1/3) -- (2.25,2/3) node[midway,right=3pt,font=\small] {$I_2$};
\draw[->,thick] (1.0,0.62) to[out=20,in=170] node[midway,above,font=\small] {$\phi_2$} (1.95,0.56);
\node[font=\small,align=left,anchor=west] at (1.08,0.25) {$\tau=\tau_2(z)$\\[2pt] $\Sigma_\tau=\phi_2^{-1}(z)$};
\end{tikzpicture}
\caption{The GIFS of Example~\ref{ex:gifs}. The fibres of $\phi_j$ are the segments $\Sigma_\tau$ (grey). The whole segment $\Sigma_\tau$, $\tau=\tau_2(z)$, is sent by $\phi_2$ to the point $z$ of the middle third $I_2$, and the canonical kernel $\kappa_2(z,\cdot)$ is the uniform distribution on it.}\label{fig:example}
\end{figure}
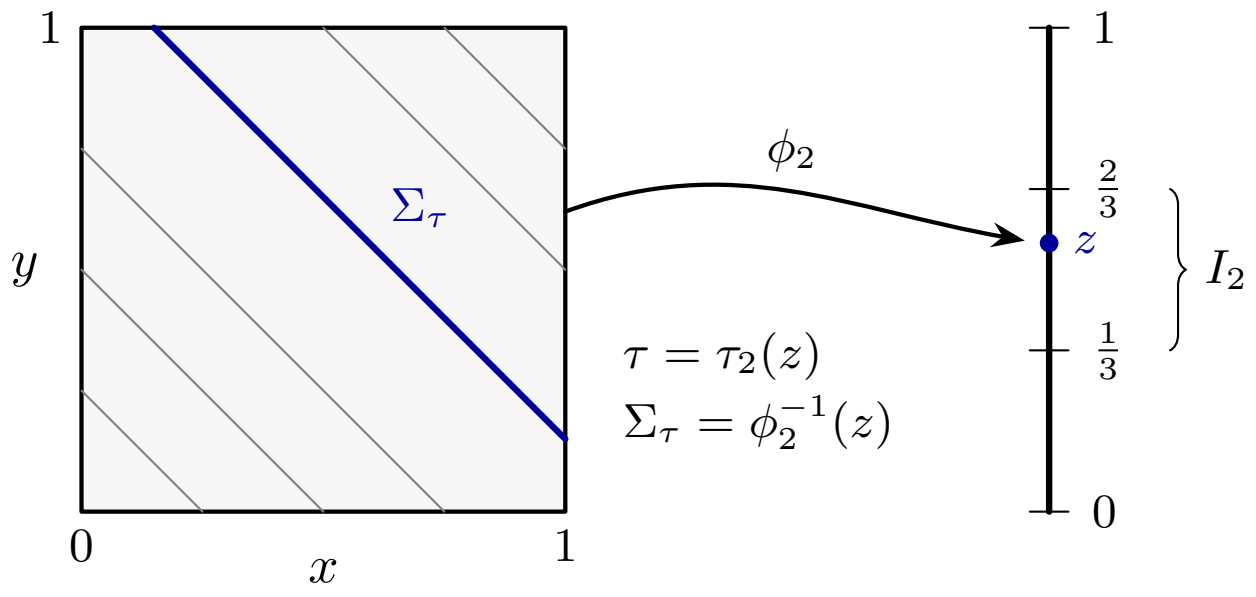

\begin{example}\label{ex:gifs}
Let $X=G=[0,1]$, $m=2$, $\lambda$ the Lebesgue measure, $q_1=q_2=q_3=\frac13$, and
$$\phi_j(x,y)=\frac{j-1+C(x+y)}3,\qquad C(\tau)=\begin{cases}\tau^2/2,&0\le\tau\le1,\\1-(2-\tau)^2/2,&1\le\tau\le2,\end{cases}$$
$$\rho_j(s,t)=0.45\,(s+t)+\gamma_j,\qquad(\gamma_1,\gamma_2,\gamma_3)=(0,\,0.05,\,0.1).$$

\emph{Reference measure.} $C$ is the distribution function of $x+y$ when $(x,y)\sim\lambda\otimes\lambda$: the density of $x+y$ is $\ell(\tau)=\min(\tau,2-\tau)=C'(\tau)$. Since $C$ is continuous and strictly increasing on $[0,2]$, $C(x+y)$ is uniformly distributed on $[0,1]$. Hence $\sigma_j=3\lambda|_{I_j}$, $I_j=[\frac{j-1}3,\frac j3]$, and $\sum_j\frac13\sigma_j=\lambda$. As $0\le C'\le1$, $|\phi_j(x,y)-\phi_j(x',y')|\le\frac13(|x-x'|+|y-y'|)$, so the $\phi_j$ are contractions and, by Corollary~\ref{cor:onepixel} with $r_{j,i}=\frac13$, $\lambda$ is the unique self-similar measure. We have $p_j=\one_{I_j}$ a.e.: there are no overlaps.

\emph{Kernels.} For $z$ in the interior of $I_j$, $\phi_j^{-1}(z)$ is the segment $\Sigma_\tau=\{(x,y)\in[0,1]^2:x+y=\tau\}$ with $\tau=\tau_j(z)=C^{-1}(3z-j+1)$, and $\kappa_j(z,\cdot)$ is the uniform distribution on it (Figure~\ref{fig:example}). Indeed, with $y=\tau-x$ and $I(\tau)=[\max(0,\tau-1),\min(1,\tau)]$, an interval of length $\ell(\tau)$,
$$\int_{[0,1]^2}F\,dx\,dy=\int_0^2A(\tau)\,\ell(\tau)\,d\tau=\int_{I_j}A(\tau_j(z))\,\sigma_j(dz),\qquad A(\tau)=\frac1{\ell(\tau)}\int_{I(\tau)}F(x,\tau-x)\,dx,$$
where the last equality holds because $z=(j-1+C(\tau))/3$ gives $3\,dz=\ell(\tau)\,d\tau$. This is property (ii) of Theorem~\ref{thm:disint}.

\emph{The fractal.} Here $a_{j,1}=a_{j,2}=0.45$ and $\Lambda=0.9$. By Corollary~\ref{cor:selfsimilar} there is a unique $\bar \mu$, characterized by
$$\bar \mu_z=\frac1{\ell(\tau)}\int_{I(\tau)}(\rho_j)\pf\big(\bar \mu_x\otimes\bar \mu_{\tau-x}\big)\,dx,\qquad\tau=\tau_j(z),\quad\text{for a.e. }z\in I_j .$$

\emph{$\bar \mu_x$ is not a Dirac measure for a.e. $x$.} By Theorem~\ref{thm:zeroone}\,(a) it suffices to show that \eqref{eq:hom} has no solution. Suppose that $g:[0,1]\to[0,1]$ is Borel and
\begin{equation}\label{eq:pexider}
0.45\,\big(g(x)+g(y)\big)+\gamma_j=g(\phi_j(x,y))\qquad\text{for a.e. }(x,y),\quad j=1,2,3 .
\end{equation}
The right-hand side is a bounded Borel function of $x+y$, so $g(x)+g(y)=F(x+y)$ for a.e. $(x,y)$, with $F$ bounded and Borel. We show that this forces $g$ to be affine, by differentiating in the sense of distributions; this is possible because $g$ and $F$ are bounded, hence integrable. Let $f_1,f_2\in C^\infty_c(0,1)$ and $\chi(x,y)=f_1(x)f_2(y)$. In the variables $(x,\tau)=(x,x+y)$ the operator $\partial_x-\partial_y$ becomes $\partial_x$, so
\begin{align*}
0&=\iint F(x+y)\,(\partial_x-\partial_y)\chi\,dx\,dy=\iint\big(g(x)+g(y)\big)\big(f_1'(x)f_2(y)-f_1(x)f_2'(y)\big)\,dx\,dy\\
&=\int g\,f_1'\int f_2-\int f_1\int g\,f_2',
\end{align*}
because $\int f_1'=\int f_2'=0$. Fixing $f_2$ with $\int f_2=1$ we get $\int g\,f_1'=c\int f_1$ for all $f_1$, with $c=\int g\,f_2'$. By definition, the distributional derivative of $g$ is $f_1\mapsto-\int g\,f_1'=-c\int f_1$, i.e. the constant $-c$; hence $g(x)=bx+e$ for a.e. $x$, with $b=-c$. Since $\sigma_j\ll\lambda$, we may substitute this in \eqref{eq:pexider}, and by continuity
$$0.45\,(b\tau+2e)+\gamma_j=b\,\frac{j-1+C(\tau)}3+e\qquad\text{for all }\tau\in[0,2].$$
As $C$ is not affine, $b=0$, and then $0.1\,e=\gamma_j$ for $j=1,2,3$, which is impossible because the $\gamma_j$ are distinct.

If instead $\gamma_1=\gamma_2=\gamma_3=\gamma\le0.1$, then the constant $g=10\gamma$ solves \eqref{eq:pexider}, and $\bar \mu$ is a constant ordinary image.
\end{example}

\section{Final remarks}\label{sec:final}

We mention some questions suggested by the results above.
\begin{enumerate}
\item[(1)] In the random case of Theorem~\ref{thm:zeroone}, what can be said about the type of $\bar \mu_x$ (atomic, singular or absolutely continuous)? By Theorem~\ref{thm:lift}, this is a question on the conditional measures of a Hutchinson measure.
\item[(2)] For $m\ge2$, for which non-canonical kernels does the zero--one law hold? Some condition is needed: if $X$ is a union of two disjoint parts and $\kappa_j(z,\cdot)$ only charges pairs of parents in the same part as $z$, the two parts do not interact and may behave differently, as in Remark~\ref{rem:ergodic}\,(1).
\item[(3)] When does $\bar \mu$ have a continuous version $x\mapsto\bar \mu_x$?
\end{enumerate}

\section*{Data availability}
No datasets were generated or analysed in this study.

\section*{Declaration of competing interest}
The author declares no competing interests.

\section*{Declaration of AI usage}
AI tools were used to assist with outlining, formulating and checking arguments, searching for examples and literature, drafting, proofreading and revising the manuscript. The author reviewed, edited and verified all content and takes full responsibility for the final text.

\end{document}